\documentclass[final]{siamart251216}

\usepackage{multirow,subcaption,enumitem}   
\usepackage{amsfonts,amssymb,mathtools,booktabs,array,microtype,graphicx,epstopdf}

\setlist[itemize]{leftmargin=2em, itemsep=0pt, parsep=0pt, topsep=0pt}
\setlist[enumerate]{leftmargin=2em, itemsep=0pt, parsep=0pt, topsep=0pt}

\ifpdf
  \DeclareGraphicsExtensions{.eps,.pdf,.png,.jpg}
\else
  \DeclareGraphicsExtensions{.eps}
\fi

\newsiamremark{remark}{Remark}

\newcommand{\ena}[1]{\lvert #1\rvert_a}
\newcommand{\rev}[1]{\textcolor{blue}{#1}}
\allowdisplaybreaks[3]
\headers{Projection-based $C^1$-CPG time-stepping for the wave equation}{Z. Li, J. Long, and L. Yi}

\title{A Projection-Based $C^1$-Continuous Petrov-Galerkin Time-Stepping Formulation for the Wave Equation: Unconditional Stability and $hp$ Error Estimates\thanks
{This work was supported by the National Natural Science Foundation of China (Nos.~12571391  and 12671434).}}

\author{Zhe Li\thanks{Department of Mathematics, Shanghai Normal University, Shanghai 200234, China.}
\and Jiahui Long\footnotemark[2]
\and Lijun Yi\footnotemark[2]\hspace{0.45em}\thanks{Corresponding author (\email{ylj5152@shnu.edu.cn}).}}

\makeatletter
\g@addto@macro\normalsize{%
  \setlength\abovedisplayskip{5pt plus 1.5pt minus 1.5pt}%
  \setlength\belowdisplayskip{5pt plus 1.5pt minus 1.5pt}%
  \setlength\abovedisplayshortskip{2pt plus 2pt minus 1pt}%
  \setlength\belowdisplayshortskip{4pt plus 2pt minus 1pt}%
}
\makeatother

\begin{document}

\maketitle

\begin{abstract}
We propose and analyze a novel projection-based $C^1$-in-time space-time Galerkin method for the linear second-order wave equation. We discretize the second-order equation directly using conforming $hp$-finite elements in space and a $C^1$-continuous Petrov-Galerkin ($C^1$-CPG) time-stepping scheme, inserting an endpoint-preserving temporal projection into the stiffness bilinear form that adds only a rank-one Legendre correction. The resulting method yields a globally $C^1$-continuous displacement, avoids temporal jump terms, and requires fewer degrees of freedom than $C^0$-in-time and discontinuous-in-time Galerkin schemes of the same degree. Using an exact equivalence with a first-order $C^0$-CPG pair and a time-weighted energy argument, we prove unconditional stability with constants independent of all mesh sizes and polynomial degrees, as well as exact nodal energy conservation in the homogeneous case. We further establish sharp space-time $hp$ error estimates in the $H^1(0,T;L^2(\Omega))$, $L^\infty(0,T;L^2(\Omega))$, and discrete nodal velocity and energy norms. Numerical experiments confirm the theoretical results and illustrate the accuracy and stability advantages over representative single-field Galerkin time-stepping schemes.
\end{abstract}



\section{Introduction}\label{sec:intro}

Second-order linear wave equations govern acoustic, elastodynamic, seismic, and electromagnetic wave propagation \cite{Evans-2010}. Over long time horizons and multi-wavelength distances, low-order discretizations suffer severely from numerical dispersion and phase pollution \cite{Ainsworth2004,IhlenburgBabuska1995}, requiring prohibitively fine meshes to preserve phase accuracy. Reliable wave simulation therefore calls for high-order accuracy in both space and time, exact discrete energy conservation without artificial damping, and unconditional stability free of Courant-Friedrichs-Lewy (CFL) restrictions. Space-time Galerkin finite element methods offer a unified variational framework that naturally accommodates arbitrary-order approximations, nonuniform partitions, local degree adaptivity, and rigorous error analysis. According to how the temporal derivatives are discretized, existing space-time Galerkin methods for the second-order wave equation fall into two main classes.

The first class introduces the auxiliary velocity $v=u_t$ to reformulate the wave equation as a first-order Hamiltonian system for $(u,v)$ prior to temporal Galerkin discretization. Within this framework, time-discontinuous Galerkin (DG) schemes \cite{Johnson1993} permit sequential time-stepping and are unconditionally stable with  degree-dependent  stability constants, yet their temporal jump terms introduce numerical dissipation and break energy conservation. Time-continuous Galerkin (or Petrov-Galerkin) schemes likewise enable sequential time-stepping \cite{BalesLasiecka1994,FrenchPeterson1996,KarakashianMakridakis2005,KoecherBause2014}; in particular, degree-dependent unconditional stability and exact nodal energy conservation were established in \cite{BalesLasiecka1994,FrenchPeterson1996}. Subsequent advances include $C^1$-regular post-processed and Galerkin-collocation methods \cite{AnselmannEtAl2020,BauseEtAl2020}, $hp$ error estimates and parallel-in-time solvers \cite{ChenLiu2024}, and a CFL-free variational stability analysis with an integrated $C^1$ displacement reconstruction \cite{Gomez2027}. Conforming space-time isogeometric methods in Hamiltonian form \cite{FerrariEtAl2025} also achieve unconditional stability without stabilization. Regardless of the temporal discretization, first-order reformulations share the drawback of doubling the spatial unknowns per step and yielding a displacement that is at most $C^0$-continuous in time without post-processing.

The second class discretizes the second-order-in-time equation directly with the displacement $u$ as the sole unknown. It comprises three established families:

\begin{itemize}
%    \item \emph{Global space-time formulations} solve a single variational problem over $\Omega\times(0,T)$. Plain conforming discretizations require a CFL condition \cite{SteinbachZank2020}; unconditional stability has been restored via stabilization, modified Hilbert transforms, or exponentially weighted spline formulations \cite{FerrariPerugia2026,SteinbachZank2020,Zank2025}, but all such methods couple all time levels globally and cannot be marched sequentially.
   
 \item \emph{Global space-time formulations} solve a single variational problem over $\Omega\times(0,T)$. Plain conforming discretizations require a CFL condition \cite{SteinbachZank2020}, whereas unconditional stability has been achieved via temporal stabilization, modified Hilbert transforms, or exponentially weighted spline formulations \cite{FerrariPerugia2026,Zank2025}. Although tensor-product stabilized schemes retain a block-triangular or banded structure that permits  time-stepping, nonlocal formulations such as those based on the modified Hilbert transform, as well as discretizations on unstructured space-time meshes, couple all time levels globally and must be solved all-at-once.    
    
 \item \emph{Combined discontinuous-continuous Galerkin (DG-CG, or $C^0$-in-time)  schemes} \cite{DongGeorgoulisMascottoWang2026,DMW-2026,Walkington2014} enforce $C^0$ continuity of the displacement and   penalize the velocity jump at each time node. They allow   time-stepping without doubling the field variables. However, the velocity jump introduces monotonic energy dissipation, and in $hp$ analyses based on time-weighted projected test functions \cite{DMW-2026}, the stability constants depend explicitly on the temporal polynomial  degree.
        
\item \emph{Direct  time-DG schemes} \cite{AntoniettiEtAl2018,AntoniettiMazzieriMigliorini2020,French1993,HH-1988,HulbertHughes1990} employ completely discontinuous temporal polynomials, allowing   time-stepping with jump terms on both the discrete  displacement and velocity  that dissipate discrete energy. Furthermore, proving unconditional stability typically requires least-squares stabilization \cite{HulbertHughes1990}, exponential inner-product weights \cite{French1993}, or a physical or exponentially induced damping term \cite{AntoniettiEtAl2018,AntoniettiMazzieriMigliorini2020}.
\end{itemize}
Structural connections between first- and second-order space-time discretizations have been analyzed in \cite{FerrariPerugiaZampa2026b}, and a unified variational framework for Galerkin-type time discretizations of parabolic and hyperbolic problems is presented in \cite{G-2026}.

The limitations of both classes motivate the central question of this work: can one design a sequential, single-field time-stepping Galerkin method directly for the second-order wave equation that (i) retains global $C^1$ regularity in time so that both the discrete displacement and velocity are continuous without jump terms, (ii) requires fewer unknowns per step than $C^0$-in-time and direct time-DG schemes of the same temporal degree, (iii) achieves unconditional stability on arbitrary time partitions with constants independent of all mesh sizes and polynomial degrees while conserving nodal energy exactly in the homogeneous case, and (iv) yields sharp space-time $hp$ error estimates without any CFL condition? To the best of our knowledge, no existing time-stepping Galerkin scheme directly discretizing the second-order wave equation simultaneously satisfies all four properties.

A natural starting point is the $C^1$-continuous Petrov-Galerkin ($C^1$-CPG) time-stepping method, which approximates the displacement by globally $C^1$ piecewise temporal polynomials and tests against discontinuous polynomials two degrees lower on each time subinterval. While an $hp$-version $C^1$-CPG method has been analyzed for second-order ordinary differential equations \cite{WZTY-2024}, applying this standard $C^1$-CPG discretization directly to the wave equation fails to conserve discrete energy and exhibits CFL-induced instability in numerical simulations (see Section~\ref{sec:ex2}). The fundamental obstruction is that the discrete velocity is one degree higher than the test space and is therefore inadmissible as a test function, preventing direct energy control of the stiffness term.

This motivates our \emph{projection-based} $C^1$-CPG formulation: we insert an endpoint-preserving temporal projection into the stiffness bilinear form so that the projected velocity lies in the temporal test space and becomes an admissible test function. In a shifted Legendre basis, this modification adds only a single rank-one correction on the highest local Legendre mode, yet restores exact nodal energy conservation and parameter-uniform unconditional stability without sacrificing global $C^1$ regularity or the minimal per-step system size.

 The main contributions of this paper are threefold:
\begin{itemize}
    \item \emph{Compact formulation and first-order equivalence.} We construct the projection-based $C^1$-CPG time-stepping scheme \eqref{eq:method}, characterize it as a rank-one Legendre perturbation of the standard $C^1$-CPG discretization (Remark~\ref{rem:rank-one}), and establish an exact algebraic equivalence with an integrated $C^1$ reconstruction of a first-order $C^0$-CPG pair (Lemma~\ref{prop:reconstruction}).
        
    \item \emph{Unconditional stability and   energy conservation.} Using this equivalence together with a local time-weighted energy argument based on exact Legendre orthogonality (Lemma~\ref{lem:weighted}), we prove unique solvability, unconditional stability with constants independent of all spatial and temporal mesh sizes and polynomial degrees, and exact nodal energy conservation in the homogeneous case (Theorem~\ref{thm:stability}).
   
  \item \emph{Sharp  space-time $hp$ error estimates.} Combining spatial Ritz estimates with two endpoint-preserving temporal projections and a moment-cancellation lemma (Lemma~\ref{lem:moment-gain}), we derive sharp space-time $hp$ error bounds
   in the $H^1(0,T;L^2(\Omega))$, $L^\infty(0,T;L^2(\Omega))$, and discrete nodal velocity and energy norms  on arbitrary time partitions without any CFL condition (Theorem~\ref{thm:hp-error} and Corollary~\ref{cor:hp-simple}).
 \end{itemize}
Numerical experiments confirm the theoretical convergence rates and illustrate the accuracy, energy-conservation, and stability advantages over combined DG-CG, direct time-DG, and standard $C^1$-CPG schemes.

The remainder of the paper is organized as follows. Section~\ref{sec:setting} introduces the model problem, the projection-based $C^1$-CPG scheme, and its comparison with DG-CG and DG schemes. Sections~\ref{sec:stability} and \ref{sec:errors} establish the stability and space-time $hp$ error analyses, respectively. Section~\ref{sec:numerics} presents the numerical experiments, and Section~\ref{sec:conclusion} concludes the paper.

\section{Model problem and fully discrete formulation}\label{sec:setting}

In this section, we introduce the model problem, the projection-based $C^1$-CPG scheme, and its comparison with related single-field Galerkin time-stepping methods.

\subsection{Notation and function spaces}\label{sec:Notation}
Let $L^2(\Omega)$ denote the standard space of square-integrable functions on $\Omega$ with inner product $(\cdot,\cdot)$ and norm $\|\cdot\|$. For $r\ge 0$, let $H^r(\Omega)$ be the Sobolev space equipped with norm $\|\cdot\|_{H^r(\Omega)}$, and let $H_0^1(\Omega)$ denote the subspace of $H^1(\Omega)$ functions with vanishing trace on $\partial\Omega$.

For a Banach space $B(\Omega)$ with norm $\|\cdot\|_{B(\Omega)}$, a time interval $J$, and an integer $k\ge 0$, the Bochner space $W^{k,m}(J;B(\Omega))$ ($1\le m\le\infty$) is equipped with the norm
\begin{equation*}
	\|\varphi\|_{W^{k,m}(J;B(\Omega))}:=
	\begin{cases}
		\displaystyle\bigg(\sum_{\ell=0}^{k}\int_{J} \|\partial_t^\ell \varphi\|_{B(\Omega)}^m \,dt\bigg)^{1/m}, & 1 \le m < \infty,\\ 
		\displaystyle\sum_{\ell=0}^{k}\operatorname*{ess\,sup}_{t \in J} \|\partial_t^\ell \varphi\|_{B(\Omega)}, & m = \infty.
	\end{cases}
\end{equation*}
We set $H^k(J;B(\Omega)):=W^{k,2}(J;B(\Omega))$, $L^2(J;B(\Omega)):=W^{0,2}(J;B(\Omega))$, and $L^\infty(J;B(\Omega)):=W^{0,\infty}(J;B(\Omega))$. When $J=(0,T)$, we abbreviate $H^k(0,T;H^r(\Omega))$ by $H^k(H^r)$ and use analogous shorthand for the other Bochner spaces.

Throughout the paper, $C$ denotes a generic positive constant that may depend on $\Omega$, $T$, and the problem coefficients, but is independent of all spatial and temporal mesh sizes and polynomial degrees.

\subsection{The wave equation and weak formulation}
Let $\Omega\subset \mathbb R^d$, $1\le d\le 3$, be a bounded Lipschitz domain and $T>0$. We consider the linear wave equation
\begin{equation}\label{eq:model}
	\left\{
	\begin{alignedat}{2}
		u_{tt} - \nabla \cdot (\alpha^2 \nabla u) & = f, & \quad & \text{in } \Omega \times (0,T), \\
		u & = 0, & \quad & \text{on } \partial\Omega \times (0,T), \\
		u = u_0, \quad u_t & = u_1, & \quad & \text{in } \Omega \times \{0\}.
	\end{alignedat}
	\right.
\end{equation}
The wave speed $\alpha$ is measurable and independent of time and satisfies $0<\alpha_{\min}\le\alpha(\boldsymbol{x})\le\alpha_{\max}<\infty$. Define
\begin{equation*}
a(z,\chi):=(\alpha^2\nabla z,\nabla \chi),\qquad
\ena{z}^2:=a(z,z),\qquad Az:=-\nabla\cdot(\alpha^2\nabla z).
\end{equation*}
The bilinear form $a(\cdot,\cdot)$ is symmetric, continuous, and coercive on $H_0^1(\Omega)$, and $\|z\|_{H^1(\Omega)}\le C\ena{z}$ for all $z\in H_0^1(\Omega)$ by Poincar\'e's inequality. For the error analysis in Section~\ref{sec:errors}, we additionally assume $\alpha\in W^{1,\infty}(\Omega)$, so that
\begin{equation}\label{eq:Acontinuous}
\|Az\|\le C\|z\|_{H^2(\Omega)}, \qquad \forall z\in H^2(\Omega)\cap H_0^1(\Omega).
\end{equation}

Following \cite{Evans-2010}, a function $u\in L^2(0,T;H_0^1(\Omega))$ with $u_t \in L^2(0,T;L^2(\Omega))$ and $u_{tt} \in L^2(0,T;H^{-1}(\Omega))$ is a weak solution of \eqref{eq:model} if
\[
\langle u_{tt},\varphi\rangle+a(u,\varphi)=(f,\varphi), 
\qquad\forall\varphi\in H_0^1(\Omega),\quad\text{a.e. }t\in(0,T),
\]
with $u(\cdot,0)=u_0$ and $u_t(\cdot,0)=u_1$, where $\langle\cdot,\cdot\rangle$ is the duality pairing between $H^{-1}(\Omega)$ and $H_0^1(\Omega)$. 
According to \cite[Section 7.2]{Evans-2010}, if $f \in L^2(0,T;L^2(\Omega))$, $u_0\in H_0^1(\Omega)$, and $u_1\in L^2(\Omega)$, then \eqref{eq:model} admits a unique weak solution $u$ with the additional regularity $u \in L^\infty(0,T;H_0^1(\Omega))$ and $u_t \in L^\infty(0,T;L^2(\Omega))$.

\subsection{Spatial finite element discretization}
Let $\{\mathcal M_h\}_h$ be a family of shape-regular and quasi-uniform meshes of simplices, quadrilaterals, or hexahedra with maximum element diameter $h$, and let $X_h \subset H_0^1(\Omega)$ be a conforming $hp$ finite element space of uniform polynomial degree $p\ge 1$. For the error analysis in Section~\ref{sec:errors}, we assume the elliptic regularity estimate
\begin{equation}\label{eq:elliptic-regularity}
	\|\psi\|_{H^2(\Omega)} \le C\|\zeta\|_{L^2(\Omega)}
\end{equation}
for any $\zeta\in L^2(\Omega)$ and $\psi\in H_0^1(\Omega)$ solving $A\psi=\zeta$. We next recall three standard spatial operators associated with $X_h$ and $a(\cdot,\cdot)$.

\begin{definition}\label{def:spatial-operators}
The discrete elliptic operator $A_h: X_h \to X_h$, the spatial $L^2$-orthogonal projection $P_h:L^2(\Omega)\to X_h$, and the Ritz projection $R_h:H_0^1(\Omega)\to X_h$ are defined by
\begin{align}
	&(A_hz,\chi)=a(z,\chi), \qquad z,\chi\in X_h,\label{D:A_h}\\
	&(P_hz,\chi)=(z,\chi), \qquad \kern 2mm z\in L^2(\Omega),\quad \chi\in X_h, \label{D:P_h}\\
	&a(R_hz-z,\chi)=0, \qquad z\in H_0^1(\Omega),\quad \chi\in X_h.\label{D:R_h}
\end{align}
\end{definition}

Testing \eqref{D:P_h} and \eqref{D:R_h} with $P_hz$ and $R_hz$, respectively, gives the stability bounds $\|P_hz\|\le\|z\|$ for $z\in L^2(\Omega)$ and $\ena{R_hz}\le\ena{z}$ for $z\in H_0^1(\Omega)$. Moreover, for any $z\in H^2(\Omega)\cap H_0^1(\Omega)$ and $\chi\in X_h$, $(A_hR_hz,\chi)=a(R_hz,\chi)=a(z,\chi)=(P_hAz,\chi)$, which yields the commuting relation
\begin{equation}\label{commutation}
A_hR_hz=P_hAz,\qquad z\in H_0^1(\Omega)\cap H^2(\Omega).
\end{equation}

By standard $hp$ approximation estimates \cite{S-1998}, Galerkin orthogonality \eqref{D:R_h}, and an Aubin--Nitsche duality argument using \eqref{eq:elliptic-regularity}, we have the following bounds for $R_h$.

\begin{lemma}\label{lem:spatial}
Under \eqref{eq:elliptic-regularity}, for any integer $m\ge 2$ and $z\in H_0^1(\Omega)\cap H^m(\Omega)$, with $\mu=\min\{p+1,m\}$,
\[
\ena{z-R_hz}\le C\frac{h^{\mu-1}}{p^{m-1}}\|z\|_{H^m(\Omega)},\qquad
\|z-R_hz\|\le C\frac{h^\mu}{p^m}\|z\|_{H^m(\Omega)}.
\]
\end{lemma}

\subsection{Temporal spaces and endpoint-preserving projection}
Let $0=t_0<t_1<\cdots<t_N=T$ be an arbitrary partition of the time
interval $[0,T]$, with subintervals $I_n:=(t_{n-1},t_n)$ and local step
sizes $\tau_n:=t_n-t_{n-1}$ for $n=1,\dots,N$. Let $q_n\ge 2$ denote the
local polynomial degree on $I_n$, and set
$\tau:=\underset{1\le n\le N}{\max}\tau_n$ and $q:=\underset{1\le n\le N}{\min}q_n$.   

For an integer $k\ge 0$ and a Hilbert space $X$, let
$\mathbb P_k(I_n;X)$ denote the space of $X$-valued polynomials on $I_n$ of
degree at most $k$. We define the temporal
$L^2$-orthogonal projection
$Q_n:L^2(I_n;L^2(\Omega))\to \mathbb P_{q_n-2}(I_n;L^2(\Omega))$ by
\begin{equation}\label{eq:Q_n}
	\int_{I_n}(Q_nz-z,\chi)\,dt=0,
	\qquad \forall\chi\in \mathbb P_{q_n-2}(I_n;L^2(\Omega)).
\end{equation}
Choosing $\chi=Q_nz$ in \eqref{eq:Q_n} and applying the
Cauchy-Schwarz inequality yields the $L^2$-stability estimate
$\|Q_nz\|_{L^2(I_n;L^2(\Omega))} \leq \|z\|_{L^2(I_n;L^2(\Omega))}$. 
Using $Q_n$, we next introduce the endpoint-preserving temporal projection from \cite{S-1998} that underpins our scheme.

\begin{definition}\label{def:time-projections}
The temporal endpoint-preserving projection $\mathcal J_n :H^1(I_n;L^2(\Omega))\to \mathbb P_{q_n-1}(I_n;L^2(\Omega))$ is defined by
\begin{equation}\label{eq:pi}
\mathcal J_n z=z(\cdot,t_{n-1})+\int_{t_{n-1}}^t Q_nz_t\,ds.
\end{equation}
For $z\in H^1(0,T;L^2(\Omega))$, define $\mathcal J_\tau z$ piecewise by $(\mathcal J_\tau z)|_{I_n}=\mathcal J_n(z|_{I_n})$ for $1\le n\le N$.
\end{definition}

The key algebraic and approximation properties of $\mathcal J_n$ are collected below; in particular, the endpoint identities imply that $\mathcal J_\tau z$ is continuous on $[0,T]$.     

\begin{lemma}\label{lem:J}
For any $z\in H^1(I_n;L^2(\Omega))$, the projection $\mathcal J_n$ satisfies
\begin{equation}\label{eq:J-properties}
(\mathcal J_n z)_t=Q_nz_t,\qquad
(\mathcal J_n z)(\cdot,t_{n-1})=z(\cdot,t_{n-1}),\qquad
(\mathcal J_n z)(\cdot,t_n)=z(\cdot,t_n).
\end{equation}
If $q_n\ge 3$, it also satisfies the orthogonality
\begin{equation}\label{eq:theta-moments}
\int_{I_n}(\mathcal J_n z-z,\chi)\,dt=0,\qquad \forall \chi\in \mathbb P_{q_n-3}(I_n;L^2(\Omega)).
\end{equation}
For any integer $1\le r\le q_n$ and any $z\in H^r(I_n;L^2(\Omega))$, the following estimate holds: 
\begin{equation}\label{eq:pi-error}
	\|z-\mathcal J_n z\|_{L^2(I_n;L^2(\Omega))}^2
	\le \left(\frac{\tau_n}{2}\right)^{2r}
	\frac{\Gamma(q_n-r+1)}{\Gamma(q_n+r-1)}\frac{1}{(q_n-1)^2}\bigl\|\partial_t^r z\bigr\|_{L^2(I_n;L^2(\Omega))}^2.
\end{equation}
Finally, for any $z\in \mathbb P_{q_n}(I_n;L^2(\Omega))$, we have 
\begin{equation}\label{eq:reconstruction-bound}
\|z-\mathcal J_n z\|_{L^\infty(I_n;L^2(\Omega))}^2
\le \frac{\tau_n}{2q_n-1}\,\|z_t\|_{L^2(I_n;L^2(\Omega))}^2.
\end{equation}
\end{lemma}

\begin{proof}
The derivative and left-endpoint identities in \eqref{eq:J-properties} follow immediately from \eqref{eq:pi}. Testing \eqref{eq:Q_n} with $\chi\equiv \int_{I_n}(Q_nz-z)\,ds\in \mathbb P_0(I_n;L^2(\Omega))$ gives
\begin{equation}\label{Q_n}
\int_{I_n}Q_nz\,dt=\int_{I_n}z\,dt \quad\text{in } L^2(\Omega).
\end{equation}
Applying \eqref{Q_n} to $z_t$ together with \eqref{eq:pi} yields the right-endpoint identity in \eqref{eq:J-properties}.

For $q_n \geq 3$ and any $\chi\in\mathbb P_{q_n-3}(I_n;L^2(\Omega))$, choose
$\varphi\in\mathbb P_{q_n-2}(I_n;L^2(\Omega))$ with $\varphi_t=\chi$.
Integrating by parts and invoking \eqref{eq:J-properties} and \eqref{eq:Q_n}, we obtain
\[
\int_{I_n}( \mathcal J_n  z-z,\chi)\,dt
=( \mathcal J_n  z-z,\varphi)|_{t=t_{n-1}}^{t_n}
-\int_{I_n}(Q_nz_t-z_t,\varphi)\,dt=0,
\]
which establishes \eqref{eq:theta-moments}. Moreover, the approximation bound \eqref{eq:pi-error} follows directly from \cite[(3.3.30)]{S-1998}.

To prove \eqref{eq:reconstruction-bound}, let $L_\ell$ be the Legendre polynomial of degree $\ell$ and set $L_{\ell,n}(t):=L_\ell\bigl((2t-t_n-t_{n-1})/\tau_n\bigr)$. Then $L_{\ell,n}(t_n)=1$, $L_{\ell,n}(t_{n-1})=(-1)^\ell$, and
\begin{equation}\label{Legendre-P}
\int_{I_n}L_{i,n}(t)L_{\ell,n}(t)\,dt=\frac{\tau_n}{2\ell+1}\delta_{i\ell},\quad
L_{\ell,n}'(t)-L_{\ell-2,n}'(t)=\frac{2(2\ell-1)}{\tau_n}L_{\ell-1,n}(t).
\end{equation}
For $z=\sum_{\ell=0}^{q_n}z_{\ell,n}L_{\ell,n}\in \mathbb P_{q_n}(I_n;L^2(\Omega))$, we set $w:=z-z_{q_n,n}(L_{q_n,n}-L_{q_n-2,n})$. 
By the properties of $L_{\ell,n}$, we obtain
$w(\cdot,t_{n-1})=z(\cdot,t_{n-1})=( \mathcal J_n  z)(\cdot,t_{n-1})$ and 
\[
w_t=z_t-\frac{2(2q_n-1)}{\tau_n}
z_{q_n,n}L_{q_n-1,n}.
\]
Since $w_t\in \mathbb P_{q_n-2}(I_n;L^2(\Omega))$ and $z_t-w_t$ is orthogonal to $\mathbb P_{q_n-2}(I_n;L^2(\Omega))$ by \eqref{Legendre-P}, 
the definition of $Q_n$ yields
$w_t=Q_nz_t=( \mathcal J_n  z)_t$.
Thus $w$ and $ \mathcal J_n  z$ share the same derivative and left-endpoint value, so $w= \mathcal J_n  z$.
Consequently,
\begin{equation}\label{eq:J-poly}
	z- \mathcal J_n  z=z_{q_n,n}(L_{q_n,n}-L_{q_n-2,n}), \qquad 
	z_t=Q_nz_t+
	\frac{2(2q_n-1)}{\tau_n}z_{q_n,n}L_{q_n-1,n}.
\end{equation}
Using the orthogonality of the two terms in the second identity and \eqref{Legendre-P},
we obtain
\begin{equation}\label{eq:zt}
	\|z_t\|_{L^2(I_n;L^2(\Omega))}^2
	\ge\frac{4(2q_n-1)}{\tau_n}\|z_{q_n,n}\|^2.
\end{equation}      
Finally, since $|L_{\ell,n}|\leq1$ on $I_n$, the first identity
in \eqref{eq:J-poly} gives $\|z- \mathcal J_n  z\|_{L^\infty(I_n;L^2(\Omega))}\leq 2\|z_{q_n,n}\|$. 
Combining this bound with \eqref{eq:zt} gives \eqref{eq:reconstruction-bound}.       
\end{proof}

\subsection{The projection-based $C^1$-CPG time-stepping scheme}\label{sec:method}
Define the temporally $C^1$-continuous trial space
\[
\mathcal U_{h\tau}=\bigl\{ \Psi \in C^1([0,T];X_h): \Psi |_{I_n}\in \mathbb P_{q_n}(I_n;X_h),\ 1\le n\le N\bigr\}.
\]
Given   initial approximations $U_{0,h},U_{1,h}\in X_h$ of $u_0,u_1$, the projection-based $C^1$-CPG scheme seeks $U\in\mathcal U_{h\tau}$ satisfying
\begin{equation}\label{eq:initial-data}
U(\cdot,t_0)=U_{0,h},\qquad U_t(\cdot,t_0)=U_{1,h},
\end{equation}
such that, on each interval $I_n$ ($1\le n\le N$),
\begin{equation}\label{eq:method}
\int_{I_n}\bigl[(U_{tt},\varphi)+a(\mathcal J_n U,\varphi)\bigr]\,dt=\int_{I_n}(f,\varphi)\,dt,
\qquad \forall \varphi\in \mathbb P_{q_n-2}(I_n;X_h).
\end{equation}
The right-endpoint values of $U$ and $U_t$ supply the initial data for the next time interval, so each time step solves a local system of size $(q_n-1)\dim X_h$.

\begin{remark}\label{rem:rank-one}
Expanding $U=\sum_{\ell=0}^{q_n}U_{\ell,n}L_{\ell,n}$ and $\varphi=\sum_{\ell=0}^{q_n-2}\varphi_{\ell,n}L_{\ell,n}$ on $I_n$ and substituting $\mathcal J_n U=U-U_{q_n,n}(L_{q_n,n}-L_{q_n-2,n})$ from \eqref{eq:J-poly} into \eqref{eq:method} yields
\begin{equation*}
\int_{I_n}\bigl[(U_{tt},\varphi)+a(U,\varphi)\bigr]\,dt
+\frac{\tau_n}{2q_n-3}a(U_{q_n,n},\varphi_{q_n-2,n})
=\int_{I_n}(f,\varphi)\,dt.
\end{equation*}
Dropping the last term on the left-hand side recovers the standard $C^1$-CPG discretization \cite{WZTY-2024}. Thus \eqref{eq:method} differs from the standard scheme only by a rank-one correction on the highest local Legendre mode, at negligible extra cost.
\end{remark}

For the stability and error analysis, we first rewrite \eqref{eq:method} in strong operator form.

\begin{lemma}\label{lem:strong}
For $U\in\mathcal U_{h\tau}$ with \eqref{eq:initial-data}, the scheme \eqref{eq:method} is equivalent to
\begin{equation}\label{eq:single-strong}
U_{tt}+A_hQ_n\mathcal J_n U=Q_nP_hf \qquad \text{in }\Omega\times I_n,\quad 1\le n\le N.
\end{equation}
\end{lemma}            
\begin{proof}          
	For any $\varphi\in\mathbb P_{q_n-2}(I_n;X_h)$, Definition~\ref{def:spatial-operators} and \eqref{eq:Q_n} yield         
	\[
	\int_{I_n}a( \mathcal J_n  U,\varphi)\,dt
	=\int_{I_n}(A_hQ_n \mathcal J_n  U,\varphi)\,dt,  \qquad 
	\int_{I_n}(f,\varphi)\,dt
	=\int_{I_n}(Q_nP_hf,\varphi)\,dt.
	\]
	Thus \eqref{eq:method} is equivalent to $\int_{I_n}(R_n,\varphi)\,d t=0$, where $R_n:=U_{tt}+A_hQ_n \mathcal J_n  U-Q_nP_hf$.  
	Since $R_n\in\mathbb P_{q_n-2}(I_n;X_h)$, taking $\varphi=R_n$ yields $\int_{I_n}\|R_n\|^2\,dt=0$, which proves \eqref{eq:single-strong}.
	
	Conversely, testing \eqref{eq:single-strong} with any $\varphi\in \mathbb P_{q_n-2}(I_n; X_h )$ and integrating over $ \Omega \times I_n$, we recover \eqref{eq:method} by reversing the above identities. 
\end{proof}

Introduce the temporally $C^0$-continuous space
\[
\mathcal V_{h\tau}=\bigl\{\Psi \in C^0([0,T];X_h): \Psi|_{I_n}\in \mathbb P_{q_n-1}(I_n;X_h),\ 1\le n\le N\bigr\}.
\]
The next lemma establishes an exact algebraic equivalence between \eqref{eq:method} and a first-order $C^0$-continuous Galerkin system.    

\begin{lemma}\label{prop:reconstruction}
Let $(Y,Z)\in\mathcal V_{h\tau}\times\mathcal V_{h\tau}$ with $Y(\cdot,t_0)=U_{0,h}$ and $Z(\cdot,t_0)=U_{1,h}$ satisfy
\begin{equation}\label{eq:two-one}
Y_t=Q_nZ,\qquad Z_t+A_hQ_nY=Q_nP_hf
\end{equation}
on each $I_n$ ($1\le n\le N$). Then \[U^\star:=U_{0,h}+\int_0^t Z\,ds\] satisfies  \eqref{eq:initial-data} and \eqref{eq:method}, with $(\mathcal J_\tau U^\star,(U^\star)_t)=(Y,Z)$. Conversely, every solution $U$ of \eqref{eq:initial-data}--\eqref{eq:method} yields a solution $(Y,Z)=(\mathcal J_\tau U,U_t)$ of \eqref{eq:two-one}.
\end{lemma}

\begin{proof}
	Let $(Y,Z)$ satisfy \eqref{eq:two-one} and define $U^\star$ as above.
	Since $Z\in\mathcal V_{h\tau}$,
	we have $U^\star\in\mathcal U_{h\tau}$.
	The initial data   
	$U^\star(\cdot,t_0)=U_{0,h}$ and
	$U^\star_t(\cdot,t_0)=U_{1,h}$
	follow from 
	$Z(\cdot,t_0)=U_{1,h}$.
	Integrating the first equation of \eqref{eq:two-one} and using \eqref{Q_n} gives 
	\[
	Y(\cdot,t_n)-Y(\cdot,t_{n-1})
	=\int_{I_n}Q_nZ\,dt
	=\int_{I_n}Z\,dt
	=U^\star(\cdot,t_n)-U^\star(\cdot,t_{n-1}).
	\]
	Since $Y(\cdot,t_0)=U^\star(\cdot,t_0)=U_{0,h}$, it follows that $Y$ and $U^\star$ coincide at all time nodes. 
	On each $I_n$, \eqref{eq:two-one} and \eqref{eq:J-properties} imply that $Y$ and $\mathcal J_n U^\star$ have the same
	derivative $Q_nZ$ and coincide at the endpoints.
	Hence, $Y= \mathcal J_n  U^\star$ on $I_n$.
	Substituting this identity and $Z=(U^\star)_t$ into the second equation of \eqref{eq:two-one} yields \eqref{eq:single-strong}, so that $U^\star$ satisfies \eqref{eq:method}.   
	
	Conversely, let $U$ solve \eqref{eq:method} with \eqref{eq:initial-data}.
	By \eqref{eq:J-properties}, the pair  $(Y,Z):=(\mathcal J_\tau U,U_t)\in \mathcal V_{h\tau}\times\mathcal V_{h\tau}$ satisfies $Y(\cdot,t_0)=U_{0,h}$ and $Z(\cdot,t_0)=U_{1,h}$.
	The two equations of \eqref{eq:two-one} follow from \eqref{eq:J-properties} and \eqref{eq:single-strong}, respectively.
\end{proof}       

%\begin{remark}\label{rem:q2-midpoint}
%When $q_n=2$, the functions $Y= \mathcal J_n  U$ and $Z=U_t$ in \eqref{eq:two-one} are affine on $I_n$, and $Q_n$ takes the time average over $I_n$.  
%Integrating \eqref{eq:two-one} over $I_n$ yields
%\[
%\frac{U(t_n)-U(t_{n-1})}{\tau_n}
%=\frac{U_t(t_n)+U_t(t_{n-1})}{2},
%\]
%\[
%\frac{U_t(t_n)-U_t(t_{n-1})}{\tau_n}
%+A_h\frac{U(t_n)+U(t_{n-1})}{2}
%=\frac{1}{\tau_n}\int_{I_n}P_hf\,dt.   
%\]
%Hence the nodal displacement and velocity obey the implicit midpoint rule with step-averaged load, which explains why $\|u-U\|_{L^\infty(L^2)}$ is sharply $O(\tau^2)$ rather than $O(\tau^3)$ when $q=2$ (see Remark~\ref{cor:orders} and Section~\ref{sec:ex1}).
%\end{remark}

\subsection{Comparison with DG-CG and DG schemes}\label{sec:comparison-methods}
Let $\varphi_n^\pm:=\varphi(t_n^\pm)$ and $[\varphi]_n:=\varphi_n^+-\varphi_n^-$, with the initial conventions $U_0^-:=U_{0,h}$ and $(U_t)_0^-:=U_{1,h}$. 
To clarify the relationship between \eqref{eq:method} and existing methods, we compare it with two representative   Galerkin schemes using the same conforming spatial space $X_h$:

\medskip
\noindent \emph{(i) Combined DG-CG scheme} \cite{DMW-2026,Walkington2014}:
On each $I_n$ ($1\le n\le N$), find $U|_{I_n}\in \mathbb P_{q_n}(I_n;X_h)$ satisfying $U_{n-1}^+=U_{n-1}^-$ such that, for all $\varphi\in\mathbb P_{q_n-1}(I_n;X_h)$,
\begin{equation}\label{eq:dgcg}
	\int_{I_n}\!\bigl[(U_{tt},\varphi)+a(U,\varphi)\bigr]\,dt+\bigl([U_t]_{n-1},\varphi_{n-1}^+\bigr) 
	= \int_{I_n}(f,\varphi)\,dt.   
\end{equation}  

\medskip
\noindent \emph{(ii) Direct DG scheme} \cite{AntoniettiEtAl2018,AntoniettiMazzieriMigliorini2020,HH-1988,HulbertHughes1990}:
On each $I_n$ ($1\le n\le N$), find $U|_{I_n}\in \mathbb P_{q_n}(I_n;X_h)$ such that, for all $\varphi\in\mathbb P_{q_n}(I_n;X_h)$,
\begin{equation}\label{eq:timedg}
	\!\int_{I_n}\!\bigl[(U_{tt},\varphi_t)+a(U, \varphi_t)\bigr]dt
	+\bigl([U_t]_{n-1}, (\varphi_t)_{n-1}^+\bigr)+ a\bigl([U]_{n-1}, \varphi_{n-1}^+\bigr)\!
	=\!\int_{I_n}(f, \varphi_t)dt.
\end{equation} 

\vskip -5mm
\begin{table}[!htbp]
\centering
\caption{Structural comparison of single-field Galerkin time-stepping schemes for uniform temporal degree $q\ge 2$ on $N$ time intervals.}
\label{tab:methods-struct}
\resizebox{\linewidth}{!}{%
\begin{tabular}{lccccc}
\toprule
Scheme & Trial/Test degree & Continuity & Total temporal DOFs & Stability constant & Nodal energy ($f=0$) \\
\midrule
Proj.\ $C^1$-CPG \eqref{eq:method} & $q\,/\,q-2$ & $C^1$ & $(q-1)N$ & parameter-independent & exact conservation \\
DG-CG \eqref{eq:dgcg} & $q\,/\,q-1$ & $C^0$ & $qN$ & $q$-dependent \cite{DMW-2026} & dissipative \\
DG \eqref{eq:timedg} & $q\,/\,q$ & $L^2$ & $(q+1)N$ & $q$-dependent & dissipative \\
\bottomrule
\end{tabular}}
\end{table}

 The main structural differences among \eqref{eq:method}, \eqref{eq:dgcg}, and \eqref{eq:timedg} are summarized in Table~\ref{tab:methods-struct}: \eqref{eq:method} yields a globally $C^1$ displacement with no jump terms, saves $\dim X_h$ unknowns per step over DG-CG and $2\dim X_h$ over DG, achieves parameter-independent unconditional stability, and conserves nodal energy exactly for $f=0$ (Theorem~\ref{thm:stability}), whereas the temporal jumps in \eqref{eq:dgcg} and \eqref{eq:timedg} dissipate energy monotonically (see Section~\ref{sec:ex2}) and their available $hp$ stability bounds \cite[Theorem~2.1]{DMW-2026} depend on $q_n$. Moreover, \eqref{eq:dgcg} and \eqref{eq:timedg} are algebraically equivalent: taking $\varphi\in\mathbb P_0(I_n;X_h)$ in \eqref{eq:timedg} (so $\varphi_t=0$) gives $[U]_{n-1}=0$ by coercivity of $a(\cdot,\cdot)$, and since $\varphi_t$ spans $\mathbb P_{q_n-1}(I_n;X_h)$ as $\varphi$ varies over $\mathbb P_{q_n}(I_n;X_h)$, \eqref{eq:timedg} reduces to \eqref{eq:dgcg} (and conversely any solution of \eqref{eq:dgcg} satisfies $[U]_{n-1}=0$ and solves \eqref{eq:timedg}), while DG-CG requires fewer unknowns per step.

\section{Nodal energy conservation and unconditional stability}\label{sec:stability}

In this section, we establish unique solvability, nodal energy conservation, and unconditional stability for the fully discrete scheme \eqref{eq:method}. We begin with local and global energy estimates for a forced variant of the first-order system \eqref{eq:two-one}.

\begin{lemma}\label{lem:weighted}
	Let $g_0,g_1\in L^2(0,T;X_h)$, and suppose that
	$(w,v)\in\mathcal V_{h\tau}\times\mathcal V_{h\tau}$ satisfies
	\begin{equation}\label{eq:forced-pair}
     w_t=Q_nv+Q_ng_0,\qquad v_t+A_hQ_nw=Q_ng_1
	\end{equation}
	on each $I_n$ with $1 \leq n \leq N$.
	Define $\mathcal E (t):=\tfrac12\bigl(\ena{w}^2+\|v\|^2\bigr)$.
	 Then  
	\begin{equation}\label{eq:local-stability}
		\int_{I_n} \mathcal E \, dt
		\le2\tau_n \mathcal E (t_{n-1})+3\tau_n^2\int_{I_n}\bigl(\ena{g_0}^2+\|g_1\|^2\bigr)\, dt,
	\end{equation}
	\begin{equation}\label{eq:global-stability}
		\max_{0\le n\le N} \mathcal E (t_n)+\int_0^T \mathcal E \, dt\le C \mathcal E (0)+C\int_0^T\bigl(\ena{g_0}^2+\|g_1\|^2\bigr)\,dt,
	\end{equation}
	where $C$ depends only on $T$.
\end{lemma}

\begin{proof}
We first prove  the local estimate \eqref{eq:local-stability}.
	Test the first equation in \eqref{eq:forced-pair} with $Q_n((t_n-t)w)$
	in the $a$-inner product and the second with $Q_n((t_n-t)v)$ in the
	spatial $L^2$-inner product.
	Since $w_t,v_t\in \mathbb P_{q_n-2}(I_n; X_h )$, the definitions of $Q_n$ and $A_h$ give
	\[
	\begin{aligned}
		\int_{I_n}a(w_t,(t_n-t)w)\,dt
		&=\int_{I_n}(t_n-t)\,a(Q_nv,w)\,dt
		+\int_{I_n}a\bigl(g_0,Q_n((t_n-t)w)\bigr)\,dt,\\
		\int_{I_n}(v_t,(t_n-t)v)\,dt
		&=-\int_{I_n}(t_n-t)\,a(Q_nw,v)\,dt
		+\int_{I_n}\bigl(g_1,Q_n((t_n-t)v)\bigr)\,dt.
	\end{aligned}
	\]
	Adding the two identities and integrating by parts, we obtain
	\begin{equation}\label{eq:weighted-start}
		-\tau_n \mathcal E (t_{n-1})+\int_{I_n} \mathcal E \, dt=M_n+D_n,
	\end{equation}
	where
	\begin{equation*}
		\begin{aligned}
			M_n&:=\int_{I_n}(t_n-t)\bigl[a(Q_nv,w)-a(Q_nw,v)\bigr]\,dt,\\
			D_n&:=\int_{I_n}\bigl[a\bigl(g_0,Q_n((t_n-t)w)\bigr)
			+\bigl(g_1,Q_n((t_n-t)v)\bigr)\bigr]\,dt.
		\end{aligned}
	\end{equation*}

	To evaluate $M_n$, expand $w$ and $v$ on $I_n$ in the shifted Legendre basis:
	\begin{equation}\label{L2-operator-Legendre_expanded}
		w=\sum_{\ell=0}^{q_n-1}w_{\ell,n}(\boldsymbol{x})L_{\ell,n}(t),
		\quad
		v=\sum_{\ell=0}^{q_n-1}v_{\ell,n}(\boldsymbol{x})L_{\ell,n}(t),
		\quad
		w_{\ell,n},v_{\ell,n}\in X_h.
	\end{equation}    
	For $m=0,1$, the Legendre expansion of $g_m$ on $I_n$ is given by
	\begin{equation}\label{f_Legendre_expanded}
		g_m=\sum_{\ell=0}^{+\infty}g^m_{\ell,n}(\boldsymbol{x})L_{\ell,n}(t),\qquad
		g^m_{\ell,n}:=\frac{2\ell+1}{\tau_n}
		\int_{I_n}g_mL_{\ell,n}(t)\,dt.
	\end{equation}
	By the orthogonality of $L_{q_n-1,n}$ and the definition of $Q_n$, we have
	$Q_nw=w-w_{q_n-1,n}L_{q_n-1,n}$ and $Q_nv=v-v_{q_n-1,n}L_{q_n-1,n}$.
	Substituting these identities into $M_n$ and using the symmetry of $a(\cdot,\cdot)$ and the orthogonality of $L_{q_n-1,n}$, we obtain      
	\begin{equation}\label{M_n}
	\begin{aligned}
		M_n
		&=\int_{I_n}(t_n-t)
		\bigl[a(w_{q_n-1,n},v)-a(v_{q_n-1,n},w)\bigr]L_{q_n-1,n}\,dt\\
		&=\bigl[a(w_{q_n-1,n},v_{q_n-2,n})-a(v_{q_n-1,n},w_{q_n-2,n})\bigr]
		\int_{I_n}\!(t_n-t)L_{q_n-1,n}L_{q_n-2,n}\,dt\\
		&=-b_{n}\bigl[a(w_{q_n-1,n},v_{q_n-2,n})
		-(v_{q_n-1,n},A_hw_{q_n-2,n})\bigr],
	\end{aligned}
	\end{equation}
	where the Legendre recurrence yields
	\[
	\int_{I_n}(t_n-t)L_{q_n-1,n}L_{q_n-2,n}\,dt
	=-b_n,\qquad b_n:=\frac{\tau_n^2(q_n-1)}{2(2q_n-1)(2q_n-3)}>0.
	\]
	Multiplying each equation in \eqref{eq:forced-pair} by $L_{q_n-2,n}$, integrating over $I_n$, and using \eqref{L2-operator-Legendre_expanded}, \eqref{f_Legendre_expanded}, and $\int_{I_n}L_{q_n-1,n}'L_{q_n-2,n}\,dt=2$, we obtain
	\[
	\begin{aligned}
		\frac{2(2q_n-3)}{\tau_n}w_{q_n-1,n}
		=v_{q_n-2,n}+g^0_{q_n-2,n}, \quad
		\frac{2(2q_n-3)}{\tau_n}v_{q_n-1,n}
		=-A_hw_{q_n-2,n}+g^1_{q_n-2,n}.
	\end{aligned}
	\]
	Substituting these identities into \eqref{M_n} and setting $a_n:=\frac{\tau_n(q_n-1)}{2q_n-1}$ and $S_n^2:=\ena{w_{q_n-1,n}}^2+\|v_{q_n-1,n}\|^2$, we obtain
	\[
	M_n=-a_nS_n^2
	+b_n\bigl[a(w_{q_n-1,n},g^0_{q_n-2,n})
	+(v_{q_n-1,n},g^1_{q_n-2,n})\bigr],
	\]     
	and therefore \eqref{eq:weighted-start} becomes
	\begin{equation}\label{eq:weighted-identity}
		\begin{aligned}
		&-\tau_n \mathcal E (t_{n-1})+\int_{I_n} \mathcal E \, dt+a_nS_n^2\\
		&=D_n+b_n\bigl[a(w_{q_n-1,n},g^0_{q_n-2,n})
		+(v_{q_n-1,n},g^1_{q_n-2,n})\bigr].
		\end{aligned}
	\end{equation}

	Set $F_n^2:=\int_{I_n}(\ena{g_0}^2+\|g_1\|^2)\,dt$ and $G_n^2:=\ena{g^0_{q_n-2,n}}^2+\|g^1_{q_n-2,n}\|^2$.
	The expansions in \eqref{f_Legendre_expanded} and the orthogonality of $L_{\ell,n}$ yield $\tau_nG_n^2/(2q_n-3)\le F_n^2$.
	Using this bound, the $L^2$-stability of $Q_n$, and the Cauchy-Schwarz and Young inequalities, we obtain
	\[
	|D_n|\le\tau_n F_n\left(2\int_{I_n} \mathcal E \, dt\right)^{1/2}
	\le\frac12\int_{I_n} \mathcal E \, dt+\tau_n^2F_n^2
	\]
	and
	\[
	\begin{aligned}
		&b_{n}\bigl|a(w_{q_n-1,n},g^0_{q_n-2,n})
		+(v_{q_n-1,n},g^1_{q_n-2,n})\bigr|\\
		&\le b_{n}S_{n}\,G_n
		\le \frac12 a_{n}S_{n}^2+\frac{b_{n}^2}{2a_{n}}G_n^2 
		\le \frac12 a_{n}S_{n}^2+\frac1{24}\tau_n^2F_n^2.
	\end{aligned}
	\]
	Inserting these bounds into \eqref{eq:weighted-identity} and collecting terms yields
	\begin{equation}\label{eq:local-stability-0}
	\int_{I_n} \mathcal E \, dt+a_nS_n^2
	\le2\tau_n \mathcal E (t_{n-1})+3\tau_n^2F_n^2,
	\end{equation}
	and dropping the nonnegative term $a_nS_n^2$ gives \eqref{eq:local-stability}.

   We next show the global estimate \eqref{eq:global-stability}. Test the two equations in
	\eqref{eq:forced-pair} with $Q_nw$ in the $a$-inner product and
	$Q_nv$ in the spatial $L^2$-inner product, respectively.
	Using the orthogonality of $Q_n$, $w_t,v_t\in \mathbb P_{q_n-2}(I_n; X_h )$, and the
	definition of $A_h$, we obtain
	\[
	\begin{aligned}
		\int_{I_n}a(w_t,w)\,dt
		&=\int_{I_n}a(Q_nv,w)\,dt
		+\int_{I_n}a\bigl(g_0,Q_nw\bigr)\,dt,\\
		\int_{I_n}(v_t,v)\,dt
		&=-\int_{I_n}a(w,Q_n v)\,dt
		+\int_{I_n}\bigl(g_1,Q_nv\bigr)\,dt.
	\end{aligned}
	\]
	Adding the two identities and using integration by parts, the Cauchy-Schwarz inequality, the $L^2$-stability of $Q_n$, and \eqref{eq:local-stability-0}, we obtain
	\[
	\begin{aligned}
	 \mathcal E (t_n)- \mathcal E (t_{n-1})
	&=\int_{I_n}\bigl[a(g_0,Q_nw)+(g_1,Q_nv)\bigr]\,dt
	\le F_n\bigg(2\int_{I_n} \mathcal E \,dt\bigg)^{1/2}\\
	&\le F_n\left[4\tau_n \mathcal E (t_{n-1})+6\tau_n^2F_n^2\right]^{1/2}.
    \end{aligned}
	\]
	Using $\sqrt{x+y} \le \sqrt{x} + \sqrt{y}$ for $x,y\ge0$, we obtain
	\[
		 \mathcal E (t_n)
		\le \mathcal E (t_{n-1})+2\sqrt{\tau_n \mathcal E (t_{n-1})}\,F_n
		+\sqrt{6}\,\tau_n F_n^2\le\bigl(\sqrt{ \mathcal E (t_{n-1})}
		+6^{1/4}\sqrt{\tau_n}\,F_n\bigr)^2.
	\]
	Taking square roots and summing over the first $n$ intervals gives
	\[
	\sqrt{ \mathcal E (t_n)}
	\le \sqrt{ \mathcal E (0)}+6^{1/4}\sum_{j=1}^n\sqrt{\tau_j}\,F_j
	\le \sqrt{ \mathcal E (0)}+6^{1/4}\bigg(T\sum_{j=1}^nF_j^2\bigg)^{1/2}.
	\]
	Squaring and using $(x+y)^2\le2x^2+2y^2$ yields
	\begin{equation}\label{eq:E(t_n)}
		 \mathcal E (t_n)
		\le2 \mathcal E (0)+2\sqrt{6}\,T\sum_{j=1}^nF_j^2
		\le2 \mathcal E (0)+2\sqrt{6}T\int_0^T\bigl(\ena{g_0}^2+\|g_1\|^2\bigr)\,dt.
	\end{equation}
	Summing \eqref{eq:local-stability} over all intervals and using \eqref{eq:E(t_n)}, we obtain
	\begin{equation}\label{eq:Lc_n}
		\int_0^T \mathcal E \, dt
		%\le 2T\max_{0\le n\le N} \mathcal E (t_n)+3T^2\int_0^T\bigl(\ena{g_0}^2+\|g_1\|^2\bigr)\,dt
		\le C \mathcal E (0)+C\int_0^T\bigl(\ena{g_0}^2+\|g_1\|^2\bigr)\,dt.
	\end{equation}
	Combining \eqref{eq:E(t_n)} and \eqref{eq:Lc_n} proves \eqref{eq:global-stability}.
\end{proof}

Combining Lemma~\ref{prop:reconstruction} and Lemma~\ref{lem:weighted} yields the main stability and energy-conservation theorem for \eqref{eq:method}.

\begin{theorem}\label{thm:stability}
	For $f\in L^2(L^2)$ and any $U_{0,h},U_{1,h}\in X_h $, the scheme
	\eqref{eq:method} with initial data \eqref{eq:initial-data} admits a unique solution $U$.
	With the discrete energy defined by \[E_U(t):=\frac12\bigl(\|U_t\|^2+\ena{U}^2\bigr),\] the following stability estimate holds
	\begin{equation}\label{eq:U-stability}
		\|U\|_{H^1(L^2)}^2+\|U\|_{L^\infty(L^2)}^2
		+\max_{0\le n\le N}E_U(t_n)
		\le CE_U(0)+C\|f\|_{L^2(L^2)}^2.
	\end{equation}
	In the homogeneous case $f=0$, the scheme conserves the nodal energy, i.e.,
	\[E_U(t_n)=E_U(0) \quad \text{for all} \quad  0\le n\le N.\]     
\end{theorem}

\begin{proof}
	By Lemma~\ref{prop:reconstruction}, $(w,v)=(\mathcal J_\tau U,U_t)$
	satisfies \eqref{eq:forced-pair} with $g_0=0$ and $g_1=P_hf$.
	Since $\mathcal J_n U$ agrees with $U$ at both endpoints
	of $I_n$ by \eqref{eq:J-properties}, the discrete energy satisfies
	\[
	E_U(t_n)= \mathcal E (t_n), \qquad 0 \leq n \leq N.
	\]
	The global estimate \eqref{eq:global-stability} and the $L^2$-stability of $P_h$ therefore give
	\begin{equation}\label{stability-1}
	\max_{0\le n\le N}E_U(t_n)
	+\int_0^T
	\bigl(\ena{\mathcal J_\tau U}^2+\|U_t\|^2\bigr)\,dt
	\le CE_U(0)+C\|f\|_{L^2(L^2)}^2.
	\end{equation}
	Using $U=U_{0,h}+\int_0^t U_t\,ds$  and $\|U_{0,h}\|\le C\ena{U_{0,h}}$ gives
	\[
		\|U\|^2
		\le 2\|U_{0,h}\|^2+2t\int_0^t\|U_t\|^2\,ds
		\le CE_U(0)+2T\|U_t\|_{L^2(L^2)}^2.
	\]
	Taking the supremum over $t$ and applying \eqref{stability-1} yields
	\[
	\|U\|_{L^\infty(L^2)}^2
	\le C E_U(0)+2T\|U_t\|_{L^2(L^2)}^2
	\le C E_U(0)+C\|f\|_{L^2(L^2)}^2.
	\]
	Together with \eqref{stability-1} and 
	$\|U\|_{H^1(L^2)}^2 \le T\|U\|_{L^\infty(L^2)}^2+\|U_t\|_{L^2(L^2)}^2$ 
	this proves \eqref{eq:U-stability}.        
    
	Suppose that $f=0$.
	Taking $\varphi=Q_nU_t\in \mathbb P_{q_n-2}(I_n; X_h )$ in \eqref{eq:method} gives
	\[
	\begin{aligned}       
	  0&=\int_{I_n}(U_{tt},U_t)\, dt
		+\int_{I_n}a\big(\mathcal J_n U,(\mathcal J_n U)_t\big)\, dt\\
		&=\frac12\bigl(\|U_t\|^2 + \ena{U}^2\bigr)\big|_{t=t_{n-1}}^{t_n}
		=E_U(t_n)-E_U(t_{n-1}).
	\end{aligned}
	\]
	The first equality uses the orthogonality of $Q_n$ in \eqref{eq:Q_n} together with
	$(\mathcal J_n U)_t=Q_nU_t$. Consequently, $E_U(t_n)=E_U(0)$ for every $0\le n\le N$.
    
    Let $D$ be the difference of two solutions with identical forcing terms and initial data.
    Applying \eqref{stability-1} to $D$ yields $\int_0^T\|D_t\|^2\,dt=0$.
    Together with $D(\cdot,0)=0$, this implies $D=0$ on $\Omega\times[0,T]$, proving uniqueness.  
	Since each time step corresponds to a finite-dimensional linear system, uniqueness also guarantees existence.
\end{proof}

\section{Error analysis}\label{sec:errors}

In this section, we derive a priori $hp$ error estimates by combining the spatial Ritz projection with two endpoint-preserving temporal projections.

\subsection{The temporal \texorpdfstring{$H^2$}{H2}-projection}\label{sec:temporal-approximation}
Following \cite{WZTY-2024}, we first recall the temporal $H^2$-projection used in the error analysis.

\begin{definition}\label{def:Pi}
	For $q_n\ge2$, define $\Pi_n:H^2(I_n;L^2(\Omega))\to \mathbb P_{q_n}(I_n;L^2(\Omega))$ by
	\begin{equation}\label{H2-projection}
		\left\{
		\begin{aligned}
			&\int_{I_n}\bigl((z-\Pi_n z)_{tt},\chi \bigr)\,dt=0,
			\qquad \forall\chi\in \mathbb P_{q_n-2}(I_n;L^2(\Omega)),\\[1mm]
			&(\Pi_n z)(\cdot,t_{n-1})=z(\cdot,t_{n-1}), \quad
			(\Pi_n z)_t(\cdot,t_{n-1})=z_t(\cdot,t_{n-1}).
		\end{aligned}
		\right.
	\end{equation}
    For $z\in H^2(0,T;L^2(\Omega))$, define $\Pi_{\tau} z$ piecewise by $(\Pi_{\tau} z)|_{I_n}=\Pi_n(z|_{I_n})$ for $1 \leq n \leq N$.
\end{definition}

Moreover, for $q_n\geq3$, choosing $\chi=\zeta$ and
$\chi=(t_n-t)\zeta$ as test functions in \eqref{H2-projection}, where
$\zeta\in L^2(\Omega)$ is arbitrary, and integrating by parts in time, we obtain
\begin{equation*}
	(\Pi_n z)(\cdot,t_n)=z(\cdot,t_n), \quad
	(\Pi_n z)_t(\cdot,t_n)=z_t(\cdot,t_n).
\end{equation*}
Consequently, if $q_n\geq 3$ for all $1\leq n\leq N$, then $\Pi_\tau z\in C^1([0,T];L^2(\Omega))$.
The following lemma collects the derivative identities and $L^\infty$-norm approximation property of $\Pi_n$.

\begin{lemma}\label{lem:Pi-max}
For any $z\in H^2(I_n;L^2(\Omega))$, the projection $\Pi_n$ satisfies
\begin{equation}\label{eq:Pi-prime}
	(\Pi_nz)_{tt}=Q_nz_{tt}, \qquad (\Pi_nz)_t=\mathcal J_n z_t.
\end{equation}
Let $q_n\ge3$ and let $r$ be an integer with $2\le r\le q_n+1$. If $z\in W^{r,\infty}(I_n;L^2(\Omega))$, then
\begin{equation*}
\|z-\Pi_nz\|_{L^\infty(I_n;L^2(\Omega))}^2\! 
\le4\!\left(\frac{\tau_n}{2}\right)^{2 r}\!
\frac{\Gamma(q_n-r+2)}{\Gamma(q_n+r-2)}
\frac1{(q_n-1)^2(q_n-2)}\big\|\partial_t^r z\big\|_{L^\infty(I_n;L^2(\Omega))}^2.
\end{equation*}
\end{lemma}
\begin{proof}
	The orthogonality in \eqref{H2-projection} and $(\Pi_n z)_{tt}\in \mathbb P_{q_n-2}(I_n;L^2(\Omega))$ imply $(\Pi_n z)_{tt}=Q_nz_{tt}$. By \eqref{eq:J-properties}, $(\Pi_n z)_t$ and $\mathcal J_n z_t$ have the same derivative and left-endpoint value, proving \eqref{eq:Pi-prime}.
	The estimate for $\Pi_n$ follows from \cite[Lemma~3.5]{WZTY-2024} together with  
	\[\|\chi\|_{L^\infty(I_n)}^2\le \|\chi\|_{L^2(I_n)}\|\chi'\|_{L^2(I_n)} \quad \text{for all}~~ \chi \in H_0^1(I_n).\]     
\end{proof}

\subsection{Discrete error equations}\label{Discrete error equations}
Let $u$ solve \eqref{eq:model}, and let $U$ satisfy \eqref{eq:method}.
Throughout the error analysis we assume $u_0,u_1\in H_0^1(\Omega)$ and take the Ritz initial values $U_{0,h}=R_hu_0$ and $U_{1,h}=R_hu_1$.
We use the decomposition
\begin{equation}\label{split}
	u_t-U_t=(u-R_h u)_t+R_h(u_t-\mathcal J_\tau u_t)+(R_h\mathcal J_\tau u_t-U_t)
	=:\rho_t+R_h\theta_1+e_1,
\end{equation}
where $\rho:=u-R_hu$, $\theta_1:=u_t-\mathcal J_\tau u_t$, and $e_1:=R_h\mathcal J_\tau u_t-U_t$.
We also set
\begin{equation*}
\theta_0:=u-\mathcal J_\tau u, \quad e_0:=\mathcal J_\tau (R_hu-U).
\end{equation*}

We next show that the pair $(e_0,e_1)$ satisfies the forced first-order system \eqref{eq:forced-pair}.

\begin{lemma}\label{lem:error-equations}
Let $u\in H^2(0,T;H^2(\Omega)\cap H_0^1(\Omega))$.
Then the pair $(e_0,e_1)\in\mathcal V_{h\tau}\times\mathcal V_{h\tau}$
satisfies the initial data $e_0(\cdot,t_0)=e_1(\cdot,t_0)=0$
and the following system on each $I_n$:
\begin{equation}\label{eq:error-pair}
(e_0)_t=Q_ne_1+Q_nR_h\theta_1, \qquad
(e_1)_t+A_hQ_ne_0=-Q_nP_h(\rho_{tt}+A\theta_0).
\end{equation}
\end{lemma}

\begin{proof}
	On each $I_n$, $e_0,e_1\in\mathbb P_{q_n-1}(I_n; X_h )$.
	By the endpoint-preserving property of $\mathcal J_\tau$ and the $C^1$ continuity of $U$, both $e_0$ and $e_1$ are continuous
at each interior time node.
	Hence, $e_0,e_1\in\mathcal V_{h\tau}$, and the Ritz initial values give $e_0(\cdot,t_0)=e_1(\cdot,t_0)=0$. 
	Applying the derivative identity in \eqref{eq:J-properties}, we derive the first equation in \eqref{eq:error-pair} as follows:       
	\[
		(e_0)_t
		=Q_n(R_hu_t-U_t)
		=Q_n(R_h\mathcal J_n u_t-U_t)+Q_nR_h(u_t-\mathcal J_n u_t)
		=Q_ne_1+Q_nR_h\theta_1.
	\]    
    
	For the second equation, \eqref{eq:J-properties} yields
	\[
	(e_1)_t
	=R_h(\mathcal J_n u_t)_t-U_{tt}
	=R_hQ_nu_{tt}-U_{tt}
	=Q_nR_hu_{tt}-U_{tt}.
	\]
	Moreover, the commuting relation \eqref{commutation} gives
	\[
		A_hQ_ne_0
		=A_hQ_nR_h\mathcal J_n u-A_hQ_n\mathcal J_n U
		=Q_nP_hA\mathcal J_n u-A_hQ_n\mathcal J_n U.
	\]
	Combining the expressions for $(e_1)_t$ and $A_hQ_ne_0$, and using \eqref{eq:single-strong}
	and \eqref{eq:model}, we obtain
	\[
	\begin{aligned}
		(e_1)_t+A_hQ_ne_0
		&=Q_nR_hu_{tt}+Q_nP_hA\mathcal J_n u
		-\bigl(U_{tt}+A_hQ_n\mathcal J_n U\bigr)\\
		&=Q_n\bigl(R_hu_{tt}+P_hA\mathcal J_n u-P_hf\bigr)\\
	% &=Q_n\bigl((R_h-P_h)u_{tt}+P_hA(\mathcal J_n u-u)\bigr)\\
		&=Q_nP_h\bigl(R_hu_{tt}-u_{tt}+A(\mathcal J_n u-u)\bigr)\\
		&=-Q_nP_h\bigl(\rho_{tt}+A\theta_0\bigr).
	\end{aligned}
	\]
	Here we have used $P_hR_hu_{tt}=R_hu_{tt}$,
	since $R_hu_{tt}\in X_h $ and $P_h$ is the
	$L^2$-orthogonal projection onto $ X_h $.
	This proves the second equation in \eqref{eq:error-pair}.
\end{proof}

	To derive an optimal $L^\infty(L^2)$-error estimate in time, we establish the following sharper estimate for the
	time integral of the velocity.
    
\begin{lemma}\label{lem:moment-gain}
	Let $(w,v)$ satisfy the hypotheses of Lemma~\ref{lem:weighted} with
	forcing $(g_0,g_1)$ and initial values $w(\cdot,t_0)=v(\cdot,t_0)=0$.
	Assume that, on each $I_n$, $q_n\ge3$ and
\begin{equation}\label{eq:forcing-moments}
\int_{I_n}(g_0,\chi) \, dt=\int_{I_n}(g_1,\chi) \, dt=0,
\qquad
\forall \chi\in \mathbb P_{q_n-3}(I_n;L^2(\Omega)).
\end{equation}
Then $R=\int_0^tv\, ds$ satisfies
\begin{equation}\label{eq:moment-gain}
\|R\|_{L^\infty(L^2)}^2 \le C\frac{\tau^2}{q}\,\int_0^T\bigl(\ena{g_0}^2+\|g_1\|^2\bigr)\, dt,
\end{equation}
where the constant $C$ depends only on $T$.
\end{lemma}
\begin{proof}
	For $m=0,1$, define $G_m:=\int_{t_{n-1}}^tQ_ng_m\,ds\in \mathbb P_{q_n-1}(I_n; X_h )$ on each $I_n$.        
	Since $q_n\ge3$, \eqref{eq:Q_n} and \eqref{eq:forcing-moments} yield $G_m(\cdot,t_{n-1})=G_m(\cdot,t_n)=0$.
	Thus, $G_m$ is continuous at all time nodes, and hence $G_m\in\mathcal V_{h\tau}$.
    
	Moreover, \eqref{eq:forcing-moments} implies that the Legendre coefficients of $g_m$ of degrees
	$0,\ldots,q_n-3$ vanish, so $Q_ng_m=g^m_{q_n-2,n}L_{q_n-2,n}$,
	where the coefficient is defined in \eqref{f_Legendre_expanded}.
	Using the derivative identity in \eqref{Legendre-P} and   
	$L_{q_n-1,n}(t_{n-1})=L_{q_n-3,n}(t_{n-1})$, we obtain
	\[
	G_m=\frac{\tau_ng^m_{q_n-2,n}}{2(2q_n-3)}\bigl(L_{q_n-1,n}-L_{q_n-3,n}\bigr).
	\]
    
	By Legendre orthogonality \eqref{Legendre-P}, the identity $\int_{I_n}\ena{Q_ng_0}^2\,dt=\frac{\tau_n}{2q_n-3}\ena{g^0_{q_n-2,n}}^2$, and the stability of $Q_n$, we obtain
	\begin{equation*}\label{eq:primitive-moment-bound-g0}
		\begin{aligned}
			\int_{I_n}|G_0|_a^2\,dt
			&=\frac{\tau_n^3|g^0_{q_n-2,n}|_a^2}{4(2q_n-3)^2}
			\left(\frac{1}{2q_n-1}+\frac{1}{2q_n-5}\right)\\
			&=\frac{\tau_n^2}{2(2q_n-1)(2q_n-5)}\int_{I_n} |Q_ng_0|_a^2 \, dt
			\le\frac{\tau_n^2}{q_n^2}\int_{I_n} |g_0|_a^2 \, dt.
		\end{aligned}
	\end{equation*}
	The same argument gives $\int_{I_n}\|G_1\|^2\,dt \le \frac{\tau_n^2}{q_n^2}\int_{I_n} \|g_1\|^2\,dt.$   
	Adding these estimates, summing over $n$, and using $\tau_n/q_n\le\tau/q$, we obtain   
	\begin{equation}\label{eq:primitive-gh}
		\int_0^T\bigl(\ena{G_0}^2+\|G_1\|^2\bigr)\,dt
		\le\frac{\tau^2}{q^2}\int_0^T\bigl(\ena{g_0}^2+\|g_1\|^2\bigr)\, dt.
	\end{equation}
    
	Since $a(\cdot,\cdot)$ is coercive on $ X_h $, $A_h$ is invertible.
	Set $z:=-A_h^{-1}(v-G_1)$ and $\xi:=w-G_0$.
	Then $z,\xi\in\mathcal V_{h\tau}$, with $z(\cdot,t_0)=\xi(\cdot,t_0)=0$.
	Using $(G_m)_t=Q_ng_m$, \eqref{eq:forced-pair}, and the commutation of $Q_n$ with $A_h$, we obtain
	\[
	z_t=-A_h^{-1}(v_t-Q_ng_1)=Q_nw, \quad
	\xi_t=w_t-Q_ng_0=Q_nv,\quad
	A_hQ_nz=-Q_nv+Q_nG_1.
	\]
	These three identities and $w=\xi+G_0$ give
	\[
		z_t=Q_n\xi+Q_nG_0,\qquad
		\xi_t+A_hQ_nz=Q_nG_1.
	\]

	Thus $(z,\xi)$ satisfies the hypotheses of
	Lemma~\ref{lem:weighted} with forcing $(G_0,G_1)$ and energy
	$\widehat{ \mathcal E }(t):=\tfrac12(\ena{z}^2+\|\xi\|^2)$.
	Applying \eqref{eq:global-stability} to $(z,\xi)$ and $(w,v)$ with zero initial data yields 
	\begin{equation}\label{eq:node-xi}
	\max_{0\le n\le N}\!\widehat{ \mathcal E }(t_n) 
	\le C\!\int_0^T\!\bigl(\ena{G_0}^2+\|G_1\|^2\bigr)\,dt,
	\quad
	\max_{0\le n\le N} \! \mathcal E (t_n)\le C\!\int_0^T\!\bigl(\ena{g_0}^2+\|g_1\|^2\bigr)\,dt.
	\end{equation}
	Applying \eqref{eq:local-stability} to both pairs and bounding their left-endpoint energies via \eqref{eq:node-xi} yields 
	\begin{align}
		\|\xi\|_{L^2(I_n;L^2(\Omega))}^2
		&
		\le C\tau_n \int_0^T\bigl(\ena{G_0}^2+\|G_1\|^2\bigr)\,dt, \label{eq:xi_L2}\\        
		\|v\|_{L^2(I_n;L^2(\Omega))}^2
		&\le C\tau_n \int_0^T\bigl(\ena{g_0}^2+\|g_1\|^2\bigr)\,dt. \label{eq:v_L2}
	\end{align}

	Since $\|\xi(\cdot,t_{n-1})\|^2\le2\widehat{ \mathcal E }(t_{n-1})$, the Cauchy-Schwarz inequality, $\xi_t=w_t-Q_ng_0=Q_nv$, the stability estimate of $Q_n$, \eqref{eq:node-xi}--\eqref{eq:v_L2}, and \eqref{eq:primitive-gh} give
	\[
	\begin{aligned}
		\|\xi\|^2
		&=\|\xi(\cdot,t_{n-1})\|^2
		+2\int_{t_{n-1}}^t(\xi,\xi_t)\,ds\\
		&\le 2\max_{0\le n\le N}\widehat{ \mathcal E }(t_n)
		+2\|\xi\|_{L^2(I_n;L^2(\Omega))}
		\|v\|_{L^2(I_n;L^2(\Omega))}\\
		&\le C\frac{\tau^2}{q}\int_0^T\bigl(\ena{g_0}^2+\|g_1\|^2\bigr)\, dt.
	\end{aligned}
	\]
	Taking the supremum over $[0,T]$ yields
	\begin{equation}\label{xi_max}
	\|\xi\|_{L^\infty(L^2)}^2\le C\frac{\tau^2}{q}\int_0^T\bigl(\ena{g_0}^2+\|g_1\|^2\bigr)\, dt.
	\end{equation}

Since $R\in\mathbb P_{q_n}(I_n;X_h)$ and $R_t=v$,
combining \eqref{eq:reconstruction-bound} with
\eqref{eq:v_L2} yields
	\begin{equation}\label{R_max}
	\|R-\mathcal J_n R\|_{L^\infty(I_n;L^2(\Omega))}^2
	\le \frac{\tau_n}{2q_n-1}\,
	\|v\|_{L^2(I_n;L^2(\Omega))}^2
	\le C\frac{\tau^2}{q}\int_0^T\bigl(\ena{g_0}^2+\|g_1\|^2\bigr)\, dt.
	\end{equation}
	By \eqref{eq:J-properties} and \eqref{eq:forced-pair}, we have $(\mathcal J_n R)_t=Q_nv=w_t-Q_ng_0=\xi_t$ on each $I_n$.
	Since $\mathcal J_\tau R$ and $\xi$ are continuous and both vanish at $t_0$, it follows that $\mathcal J_\tau R=\xi$ on $\Omega\times[0,T]$.
	Combining $R=(R-\mathcal J_\tau R)+\xi$ with \eqref{xi_max} and \eqref{R_max} proves    \eqref{eq:moment-gain}.
\end{proof}

\subsection{Space-time error estimates}\label{Error}

For integers $q_n \ge 2$ and $1 \le r \le q_n$, define  
\begin{equation}\label{eq:b}
	b_{r,n}^2=
	\left(\frac{\tau_n}{2}\right)^{2r}
	\frac{\Gamma(q_n-r+1)}{\Gamma(q_n+r-1)}\frac1{(q_n-1)^2}.
\end{equation}
For integers $s_n$ satisfying $2\le s_n\le q_n+1$ on each $I_n$, define  
\begin{equation}\label{eq:Ftau}
  \mathcal F_\tau ^2=\sum_{n=1}^N b_{s_n-1,n}^2
 \left(\|\partial_t^{s_n-1}u\|_{L^2(I_n;H^2(\Omega))}^2+
         \|\partial_t^{s_n}u\|_{L^2(I_n;H^1(\Omega))}^2\right).
\end{equation}
For a fixed spatial regularity index $m\ge2$, let $\mu=\min\{p+1,m\}$ and define
\begin{equation}\label{eq:spatial-data}
  \mathcal S_0 =\frac{h^\mu}{p^m}\|u\|_{H^2(H^m)},\qquad
  \mathcal S_1 =\frac{h^{\mu-1}}{p^{m-1}}\|u\|_{H^2(H^m)}.        
\end{equation}

We are now ready to state the main space-time $hp$ error estimates.

\begin{theorem}\label{thm:hp-error}
		Let $u$ solve \eqref{eq:model}, and let $U$ solve \eqref{eq:method}.
	For a fixed integer $m\ge2$, suppose that
	$u\in H^2(0,T;H^m(\Omega)\cap H_0^1(\Omega))$ and that, on each $I_n$,
	\[
	u|_{I_n}\in H^{s_n-1}(I_n;H^2(\Omega))
	\cap H^{s_n}(I_n;H^1(\Omega))
	\quad\text{for an integer}~~2\le s_n\le q_n+1.
	\]   
	Then the following estimates hold
	\begin{align}
		\|u-U\|_{H^1(L^2)}+\max_{0\le n\le N}\|(u_t-U_t)(\cdot,t_n)\|
		&\le C( \mathcal S_0 + \mathcal F_\tau ),\label{eq:main-hp-L2}\\[1.5mm]
		\max_{0\le n\le N}\ena{(u-U)(\cdot,t_n)}
		&\le C( \mathcal S_1 + \mathcal F_\tau ).\label{eq:main-hp-H1}
	\end{align} 
	If every $q_n\ge3$ and additionally $u|_{I_n}\in W^{s_n,\infty}(I_n;H^1(\Omega))$, then
	\begin{equation}\label{eq:main-hp-max}
		\|u-U\|_{L^\infty(L^2)}
		\le C \mathcal S_0
		+C\max_{1\le n\le N}
		\left\{\frac{\tau_nb_{s_n-1,n} }{(q_n-2)^{1/2}}\,
		\|\partial_t^{s_n}u\|_{L^\infty(I_n;H^1(\Omega))}\right\}
		+C\frac{\tau}{\sqrt q} \mathcal F_\tau .
	\end{equation}
	If $q=\underset{1\le n\le N}{\min} q_n=2$, the generally optimal bound is instead     
	\begin{equation}\label{eq:q2-max}
		\|u-U\|_{L^\infty(L^2)}\le C( \mathcal S_0 + \mathcal F_\tau ).
	\end{equation}      
\end{theorem}

\begin{proof}
	By Lemma~\ref{lem:error-equations}, the pair $(e_0,e_1)$ has zero
	initial values and satisfies \eqref{eq:forced-pair} with
	$g_0=R_h\theta_1$ and $g_1=-P_h(\rho_{tt}+A\theta_0)$.
	Using the stability of $R_h$ and $P_h$ together with the operator bound \eqref{eq:Acontinuous}, we obtain
	\[
	\ena{g_0}\le\ena{\theta_1}\le C\|\theta_1\|_{H^1(\Omega)},
	\qquad
	\|g_1\|\le\|\rho_{tt}\|+C\|\theta_0\|_{H^2(\Omega)}.
	\]
	Applying \eqref{eq:global-stability} and using these bounds gives
	\begin{equation}\label{eq:e01-bound}
		\begin{aligned}
		&\|e_1\|_{L^2(L^2)}^2
		+\max_{0\le n\le N}\bigl(\ena{e_0(\cdot,t_n)}^2+\|e_1(\cdot,t_n)\|^2\bigr)\\           
		&\le C\bigl(\|\theta_1\|_{L^2(H^1)}^2
			+\|\theta_0\|_{L^2(H^2)}^2
			+\|\rho_{tt}\|_{L^2(L^2)}^2\bigr).
			\end{aligned}
	\end{equation}
    
	% Since $\mathcal J_n$ acts only in time, it commutes with spatial weak derivatives. 
	
	Applying \eqref{eq:pi-error} with $r=s_n-1$ to
	both $u$ and $u_t$, then summing over $n$ and
	using \eqref{eq:Ftau}, we obtain    
	\begin{equation}\label{eq:theta-bound}
		\|\theta_0\|_{L^2(H^2)}^2+\|\theta_1\|_{L^2(H^1)}^2\le \mathcal F_\tau ^2.
	\end{equation}
	Applying
	Lemma~\ref{lem:spatial} and the equivalence of $\|\cdot\|_{H^1(\Omega)}$ and $\ena{\cdot}$ on
	$H_0^1(\Omega)$ yields
	\begin{equation}\label{eq:rho-bound}
		\|\rho\|_{H^2(L^2)}\le C \mathcal S_0 ,\qquad
		\|\rho\|_{H^1(H^1)}\le C \mathcal S_1 .
	\end{equation}
	Substituting \eqref{eq:theta-bound} and \eqref{eq:rho-bound}
	into \eqref{eq:e01-bound} gives
	\begin{equation}\label{eq:e01-bound-1}
		\|e_1\|_{L^2(L^2)}^2
		+\max_{0\le n\le N}
		\bigl(\ena{e_0(\cdot,t_n)}^2+\|e_1(\cdot,t_n)\|^2\bigr)
		\le C\bigl( \mathcal S_0 ^2+ \mathcal F_\tau ^2\bigr).
	\end{equation}

    From \eqref{split}, the triangle inequality, the stability of $R_h$, and \eqref{eq:theta-bound}\rev{--}\eqref{eq:e01-bound-1}, we obtain 
	\begin{equation}\label{eq:err-L2-bound-2}
		\|u_t-U_t\|_{L^2(L^2)}
		\le \|\rho\|_{H^1(L^2)}+C\|\theta_1\|_{L^2(H^1)}
		+\|e_1\|_{L^2(L^2)}
		\le C( \mathcal S_0 + \mathcal F_\tau ).
	\end{equation}

	The Ritz initial values give $u-U=\rho(\cdot,t_0)+\int_0^t(u_t-U_t)\,ds$.
	Using the Cauchy-Schwarz inequality, the time-trace  inequality $\|\rho(\cdot,t_0)\|\le C\|\rho\|_{H^1(L^2)}$, and \eqref{eq:rho-bound} and \eqref{eq:err-L2-bound-2}, we obtain
	\begin{align}
		\|u-U\|_{L^2(L^2)}
		&\le C \sqrt T\|\rho\|_{H^1(L^2)}+T\|u_t-U_t\|_{L^2(L^2)}
		\le C( \mathcal S_0 + \mathcal F_\tau ),\\
		\|u-U\|_{L^\infty(L^2)}
		&\le C\|\rho\|_{H^1(L^2)}+\sqrt T\|u_t-U_t\|_{L^2(L^2)}
		\le C( \mathcal S_0 + \mathcal F_\tau ).
	\end{align}

    At every node $t_n$, endpoint preservation in \eqref{eq:J-properties} gives \[(u_t-U_t)(\cdot,t_n)=(\rho_t+e_1)(\cdot,t_n), \quad (u-U)(\cdot,t_n)=(\rho+e_0)(\cdot,t_n).\]
        Applying the time-trace inequality and $\mathcal S_0 =(h/p) \mathcal S_1 \le\operatorname{diam}(\Omega) \mathcal S_1 $, we deduce
    from \eqref{eq:rho-bound} and \eqref{eq:e01-bound-1} that    
    \begin{align}
    \max_{0\le n\le N}\|(u_t-U_t)(\cdot,t_n)\|
    &\le C\|\rho\|_{H^2(L^2)}+\max_{0\le n\le N}\|e_1(\cdot,t_n)\|
    \le C( \mathcal S_0 + \mathcal F_\tau ),\label{eq:max-ut}\\ 
    \max_{0\le n\le N}\ena{(u-U)(\cdot,t_n)}
    &\le C\|\rho\|_{H^1(H^1)}+\max_{0\le n\le N}\ena{e_0(\cdot,t_n)}
    \le C( \mathcal S_1 + \mathcal F_\tau ).\label{eq:max-u}
    \end{align}
    Combining the estimates \eqref{eq:err-L2-bound-2}--\eqref{eq:max-u} yields \eqref{eq:main-hp-L2},  \eqref{eq:main-hp-H1}, and \eqref{eq:q2-max}.
   
   We next prove \eqref{eq:main-hp-max}. Assume $q_n\ge3$ and $u|_{I_n}\in W^{s_n,\infty}(I_n;H^1(\Omega))$ for every $n$. Let $\eta_\rho\in\mathcal U_{h\tau}$ solve \eqref{eq:method} with zero initial data and forcing  $-\rho_{tt}$. Theorem~\ref{thm:stability} yields   
	\begin{equation}\label{eq:eta_rho}
		\|\eta_\rho\|_{L^\infty(L^2)}\le C\|\rho\|_{H^2(L^2)}.
	\end{equation}
	By Lemma~\ref{prop:reconstruction}, its associated pair $(\mathcal J_\tau \eta_\rho,(\eta_\rho)_t)$ satisfies, on each $I_n$,
	\[
	(\mathcal J_\tau \eta_\rho)_t=Q_n(\eta_\rho)_t,\qquad
	(\eta_\rho)_{tt}+A_hQ_n\mathcal J_\tau \eta_\rho=-Q_nP_h\rho_{tt}.
	\]
	Subtracting these equations from \eqref{eq:error-pair} shows that
	$w=e_0-\mathcal J_\tau \eta_\rho$ and $v=e_1-(\eta_\rho)_t$ satisfy
	\eqref{eq:forced-pair} with zero initial data, $g_0=R_h\theta_1$, and $g_1=-P_hA\theta_0$.
	By \eqref{eq:theta-moments}, we have
	\[
	  \int_{I_n}(g_0,\chi)\, dt = \int_{I_n}(g_1,\chi)\, dt=0, \qquad \forall \chi\in \mathbb P_{q_n-3}(I_n;L^2(\Omega)).
	\]
	Moreover, the stability of $R_h$ and $P_h$, \eqref{eq:Acontinuous}, and \eqref{eq:theta-bound} yield
	\begin{equation}\label{g_01}
		\int_0^T\bigl(\ena{g_0}^2+\|g_1\|^2\bigr)\,dt\le C \mathcal F_\tau ^2.
	\end{equation}

%	Set $\varepsilon_\tau:=R_h\Pi_\tau u-U-\eta_\rho$. Since $q_n\ge3$, $\varepsilon_\tau$ is continuous at the time nodes and $\varepsilon_\tau(\cdot,t_0)=0$.
%	On each $I_n$, \eqref{eq:Pi-prime} yields $(\varepsilon_\tau)_t=e_1-(\eta_\rho)_t=v$,  
%	hence $\varepsilon_\tau=\int_0^t v\,ds$.
%	Applying Lemma~\ref{lem:moment-gain} and \eqref{g_01},
%	we obtain $\|\varepsilon_\tau\|_{L^\infty(L^2)}\le C\frac{\tau}{\sqrt q} \mathcal F_\tau $.
%
%    We use the exact decomposition $u-U=\rho+R_h(u-\Pi_\tau u)+\eta_\rho+\varepsilon_\tau.$  
%	For the first and third terms, the time-trace inequality, \eqref{eq:eta_rho}, and \eqref{eq:rho-bound} give
%	\[
%	\|\rho\|_{L^\infty(L^2)}+\|\eta_\rho\|_{L^\infty(L^2)}
%	\le C\|\rho\|_{H^2(L^2)}\le C \mathcal S_0 .
%	\]

Let $u-U=\rho+R_h(u-\Pi_\tau u)+\eta_\rho+\varepsilon_\tau$ with
 $\varepsilon_\tau:=R_h\Pi_\tau u-U-\eta_\rho$.  Since $q_n\ge3$, $\varepsilon_\tau$ is continuous at the time nodes and $\varepsilon_\tau(\cdot,t_0)=0$.
	On each $I_n$, \eqref{eq:Pi-prime} yields $(\varepsilon_\tau)_t=e_1-(\eta_\rho)_t=v$,  
	hence $\varepsilon_\tau=\int_0^t v\,ds$.
	Applying Lemma~\ref{lem:moment-gain} and \eqref{g_01},
	we obtain $\|\varepsilon_\tau\|_{L^\infty(L^2)}\le C\frac{\tau}{\sqrt q} \mathcal F_\tau $.    
	For the first and third terms in the decomposition, using the time-trace inequality, \eqref{eq:eta_rho}, and \eqref{eq:rho-bound} gives
	\[
	\|\rho\|_{L^\infty(L^2)}+\|\eta_\rho\|_{L^\infty(L^2)}
	\le C\|\rho\|_{H^2(L^2)}\le C \mathcal S_0 .
	\]
	For the second term in the decomposition, using the stability of $R_h$, Lemma~\ref{lem:Pi-max}, and \eqref{eq:b} gives
	\[
	\begin{aligned}
	\|R_h(u-\Pi_\tau u)\|_{L^\infty(L^2)}
	%&\le C\|u-\Pi_\tau u\|_{L^\infty(H^1)} \\
	&\le C\max_{1\le n\le N}
	\left\{\frac{\tau_nb_{s_n-1,n} }{(q_n-2)^{1/2}}\,
	\|\partial_t^{s_n}u\|_{L^\infty(I_n;H^1(\Omega))}\right\}.
	\end{aligned}
	\]
	Combining the bounds for all four terms proves \eqref{eq:main-hp-max}.
\end{proof}

Under global temporal regularity, Theorem~\ref{thm:hp-error} yields explicit space-time $hp$ convergence rates in terms of $h$, $p$, $\tau$, and $q$.

\begin{corollary}\label{cor:hp-simple}
Retain the hypotheses of Theorem~\ref{thm:hp-error}.
For fixed integers $m,s\geq2$, let $\mu=\min\{p+1,m\}$ and $\nu=\min\{q+1,s\}$.
Suppose that $u\in H^2(0,T;H^m(\Omega)\cap H_0^1(\Omega)) \cap H^s(0,T;H^2(\Omega))$.
Then      
\begin{equation}\label{eq:simple-L2}
\|u-U\|_{H^1(L^2)}+\max_{0\le n\le N}\|(u_t-U_t)(\cdot,t_n)\|
 \le C\frac{h^\mu}{p^m}\|u\|_{H^2(H^m)}
 +C\frac{\tau^{\nu-1}}{q^{s-1}}\|u\|_{H^s(H^2)},
\end{equation}      
\begin{equation}\label{eq:simple-H1}   
 \max_{0\le n\le N}\ena{(u-U)(\cdot,t_n)}
 \le C\frac{h^{\mu-1}}{p^{m-1}}\|u\|_{H^2(H^m)}
 + C\frac{\tau^{\nu-1}}{q^{s-1}}\|u\|_{H^s(H^2)}.
\end{equation}        
If $q\ge3$ and $u\in W^{s,\infty}(0,T;H^2(\Omega))$, then
\begin{equation}\label{eq:improved-hp}
 \|u-U\|_{L^\infty(L^2)}
 \le C\frac{h^\mu}{p^m}\|u\|_{H^2(H^m)}
 +C\frac{\tau^{\nu}}{q^{s-1/2}}\|u\|_{W^{s,\infty}(H^2)}.
\end{equation}
If $q=2$, the bound for $\|u-U\|_{L^\infty(L^2)}$ is given by the right-hand side of \eqref{eq:simple-L2}.   
\end{corollary}

\begin{proof}
Choose $s_n=\min\{q_n+1,s\}$ and $r=s_n-1$ in \eqref{eq:b}. For fixed $s$,   using Stirling's formula, we obtain
	\begin{equation}\label{eq:fixed-s-weight}
		b_{s_n-1,n}^2
		=\left(\frac{\tau_n}{2}\right)^{2s_n-2}
		\frac{\Gamma(q_n-s_n+2)}{\Gamma(q_n+s_n-2)}
		\frac{1}{(q_n-1)^2}
		\le C\frac{\tau_n^{2s_n-2}}{q_n^{2s-2}}.
	\end{equation}
	Since $\nu\le s_n\le s$ and $\tau_n\le\tau\le T$, we have $\tau_n^{s_n-1}\le C\tau^{\nu-1}$ and $\tau_n^{s_n}\le C\tau^\nu$.
	Combining these two estimates with $q_n\geq q$, \eqref{eq:Ftau}, and \eqref{eq:fixed-s-weight},
	we obtain
	\begin{equation}\label{eq:FT-Phi-estimate}
		 \mathcal F_\tau\!
		\le \!C\frac{\tau^{\nu-1}}{q^{s-1}}\|u\|_{H^s(H^2)},   \kern 3mm     
		\frac{\tau_nb_{s_n-1,n} }{(q_n-2)^{1/2}}\|\partial_t^{s_n}u\|_{L^\infty(I_n;H^1(\Omega))}\!   
		\leq \!\frac{C\tau^{\nu}}{q^{s-\frac{1}{2}}}\|u\|_{W^{s,\infty}(H^1)}.
	\end{equation}
	The first estimate holds for $q_n\geq2$, while the second requires $q_n\geq3$.
    
	Substituting the bound for $\mathcal F_\tau$ and the spatial factors
	from \eqref{eq:spatial-data} into \eqref{eq:main-hp-L2} and \eqref{eq:main-hp-H1} yields
	\eqref{eq:simple-L2} and \eqref{eq:simple-H1}.
	For $q=2$, the corresponding bound for $\|u-U\|_{L^\infty(L^2)}$ follows from \eqref{eq:q2-max} in the same way.
	By \eqref{eq:FT-Phi-estimate}, we obtain
	\[
	\frac{\tau}{\sqrt q} \mathcal F_\tau
	\le C\frac{\tau^\nu}{q^{s-\frac{1}{2}}}\|u\|_{H^s(H^2)}
	\le C\frac{\tau^\nu}{q^{s-\frac{1}{2}}}
	\|u\|_{W^{s,\infty}(H^2)}.
	\]
	Combining this bound with the second estimate in \eqref{eq:FT-Phi-estimate} and \eqref{eq:spatial-data}
	yields \eqref{eq:improved-hp}.
\end{proof}

\begin{remark}\label{cor:orders}
	Fix uniform polynomial degrees $p$ in space and $q_n=q$ in time.
	Under the regularity assumptions of
	Corollary~\ref{cor:hp-simple} with $m\ge p+1$ and $s \ge q+1$, we obtain
	\[
	\|u-U\|_{H^1(L^2)}=O(h^{p+1}+\tau^q),\quad
	\|u-U\|_{L^\infty(L^2)}=
	\begin{cases}
		O(h^{p+1}+\tau^{q+1}),&q\ge3,\\
		O(h^{p+1}+\tau^q),&q=2.
	\end{cases}
	\]
On fixed meshes, spectral convergence is achieved as $p$ and $q$ increase for sufficiently smooth solutions.      
\end{remark}

\section{Numerical experiments}\label{sec:numerics}

In this section, the spatial domain is discretized using uniform square meshes of side length $h$ and tensor-product
$Q_p$ finite elements.
The temporal discretization uses a uniform time step $\tau$ and polynomial degree $q$.
We set $e:=u-U$ and use ``order'' to denote the observed convergence rate.

\subsection{Example 1: convergence tests and accuracy comparison}\label{sec:ex1}
Consider \eqref{eq:model} on $\Omega=(0,1)^2$ with $T=1$ and squared wave speed    $\alpha^2(x,y)=1+\tfrac12\cos(xy)$.   
The smooth exact solution is given by   
\[
u(x,y,t)=\sin(\pi x)\sin(\pi y)\cos\bigl(\pi t+\tfrac14(x^2+y^2)\bigr).   
\]

\begin{figure}[!htp]        
	\centering
	\begin{minipage}{0.45\linewidth}
		\centering
		\includegraphics[width=\linewidth, height=0.25\textheight, keepaspectratio]{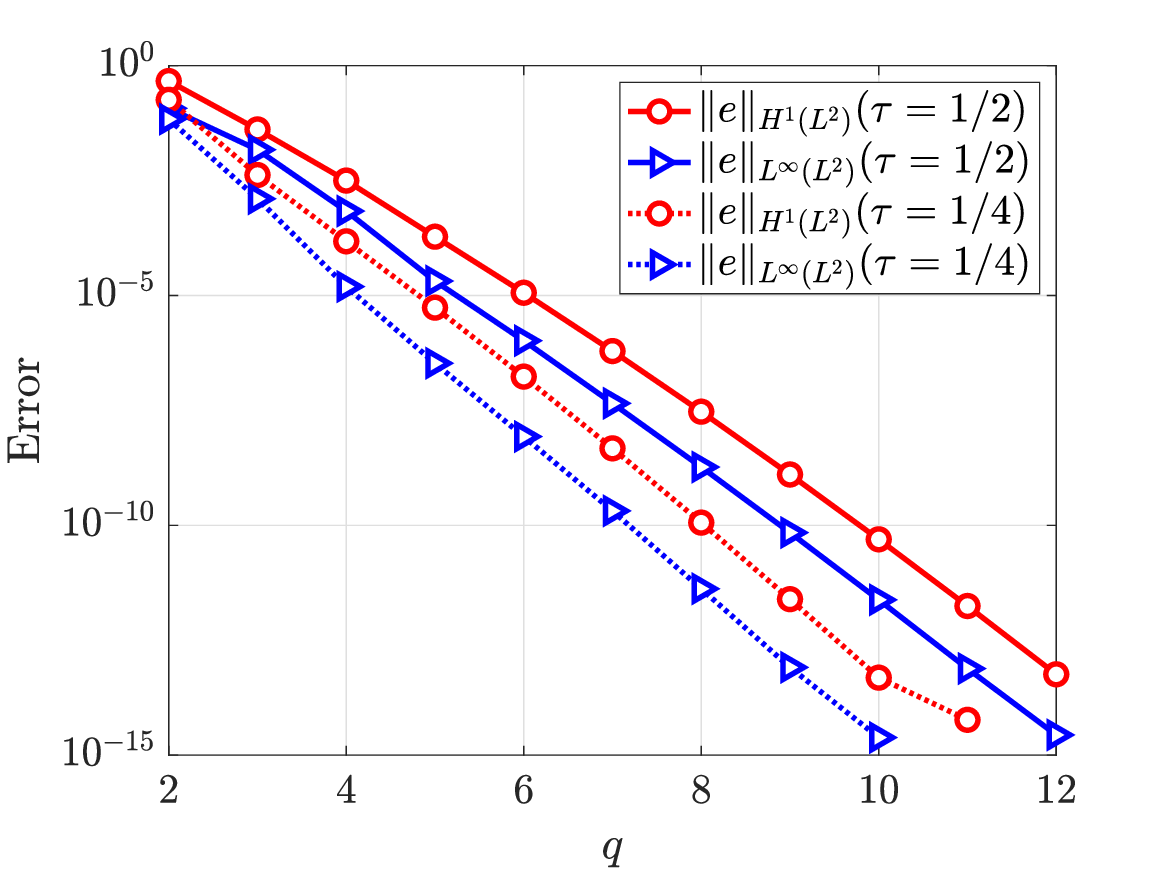}
	\end{minipage}      
	\begin{minipage}{0.45\linewidth}
		\centering
		\includegraphics[width=\linewidth, height=0.25\textheight, keepaspectratio]{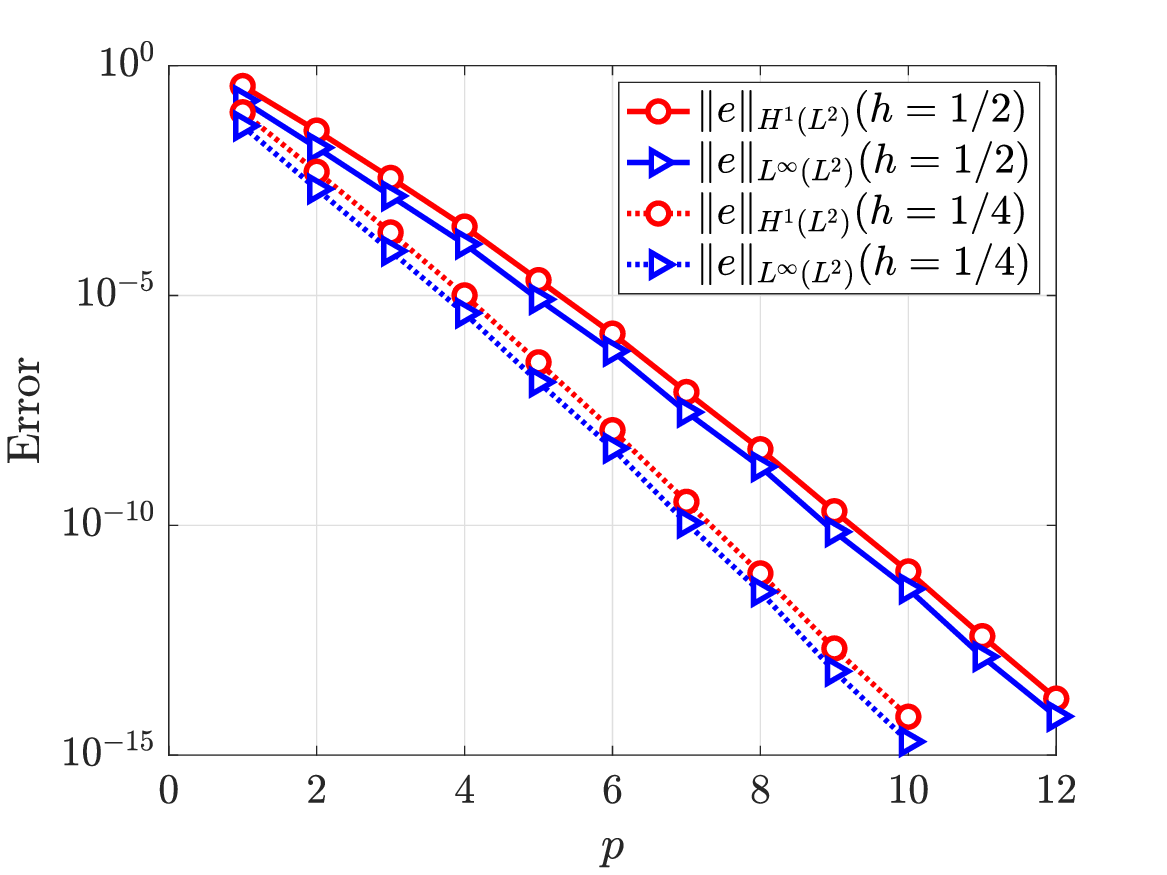}     
	\end{minipage}
	\caption{Example 1: errors under degree refinement in time (left) and space (right).}
	\label{fig:ex1-pconv}
\end{figure}

Table~\ref{tab:ex1-temp-h} presents the temporal $h$-version convergence results for $q=2,3,4$ with fixed $(h,p)=(1/4,10)$.
Consistent with Corollary~\ref{cor:hp-simple} and Remark~\ref{cor:orders}, $\|e\|_{H^1(L^2)}$ converges at the rate $O(\tau^q)$ for every $q$, while $\|e\|_{L^\infty(L^2)}$ converges at $O(\tau^{q+1})$ for $q=3,4$ and
$O(\tau^2)$ for $q=2$.
Furthermore, the nodal velocity and energy errors exhibit superconvergence of order $O(\tau^{2q-2})$, consistent with the nodal superconvergence established for second-order ordinary differential equations in \cite{WZTY-2024}.
 Table~\ref{tab:ex1-spat-h} shows spatial $h$-version convergence rates of $O(h^{p+1})$ in both $H^1(L^2)$ and $L^\infty(L^2)$ for $p=1,2,3$, with $(\tau,q)=(1/16,8)$ fixed.
Figure~\ref{fig:ex1-pconv} illustrates spectral convergence in both time and space.    

\begin{table}[!htbp]
	\centering
	\caption{Example 1: errors under time-step refinement.}
	\label{tab:ex1-temp-h}
	\renewcommand{\arraystretch}{0.82}
	\resizebox{1\linewidth}{!}{%
		\begin{tabular}{cccccccccc}
			\toprule
			\multirow{2}{*}{$q$} & \multirow{2}{*}{$\tau$} 
			& \multicolumn{2}{c}{$\|e\|_{H^1(L^2)}$}
			& \multicolumn{2}{c}{$\|e\|_{L^\infty(L^2)}$}
			& \multicolumn{2}{c}{$\max\|e_t(\cdot,t_n)\|$}
			& \multicolumn{2}{c}{$\max|e(\cdot,t_n)|_a$}\\
			\cmidrule(lr){3-4}\cmidrule(lr){5-6}\cmidrule(lr){7-8}\cmidrule(lr){9-10}
			& & error & order & error & order & error & order & error & order\\
			\midrule
			\multirow{3}{*}{2} 
			& $1/64$  & $8.24\text{e-}04$ & 2.00 & $3.47\text{e-}04$ & 2.00 & $1.51\text{e-}03$ & 2.00 & $1.87\text{e-}03$ & 2.00 \\
			& $1/128$ & $2.06\text{e-}04$ & 2.00 & $8.67\text{e-}05$ & 2.00 & $3.79\text{e-}04$ & 2.00 & $4.68\text{e-}04$ & 2.00 \\
			& $1/256$ & $5.15\text{e-}05$ & 2.00 & $2.17\text{e-}05$ & 2.00 & $9.47\text{e-}05$ & 2.00 & $1.17\text{e-}04$ & 2.00 \\
			\midrule
			\multirow{3}{*}{3} 
			& $1/32$  & $6.09\text{e-}06$ & 3.03 & $3.39\text{e-}07$ & 3.99 & $1.66\text{e-}06$ & 3.99 & $1.83\text{e-}06$ & 3.99 \\
			& $1/64$  & $7.57\text{e-}07$ & 3.01 & $2.12\text{e-}08$ & 4.00 & $1.04\text{e-}07$ & 4.00 & $1.14\text{e-}07$ & 4.00 \\
			& $1/128$ & $9.45\text{e-}08$ & 3.00 & $1.32\text{e-}09$ & 4.00 & $6.51\text{e-}09$ & 4.00 & $7.15\text{e-}09$ & 4.00 \\
			\midrule
			\multirow{3}{*}{4}  
			& $1/16$  & $5.50\text{e-}07$ & 4.02 & $1.23\text{e-}08$ & 5.14 & $1.45\text{e-}08$ & 5.92 & $1.69\text{e-}08$ & 5.97 \\
			& $1/32$  & $3.43\text{e-}08$ & 4.00 & $3.61\text{e-}10$ & 5.09 & $2.02\text{e-}10$ & 6.17 & $2.49\text{e-}10$ & 6.08 \\
			& $1/64$  & $2.14\text{e-}09$ & 4.00 & $1.09\text{e-}11$ & 5.04 & $3.13\text{e-}12$ & 6.01 & $3.86\text{e-}12$ & 6.01 \\
			\bottomrule
	\end{tabular}}
\end{table}

\begin{table}[!htbp]
	\centering
	\caption{Example 1: errors under spatial mesh refinement.}
	\label{tab:ex1-spat-h}
	%\footnotesize
	\renewcommand{\arraystretch}{0.82}
	\setlength{\tabcolsep}{10pt}
	\begin{tabular}{cccccc}
		\toprule
		\multirow{2}{*}{$p$} & \multirow{2}{*}{$h$}
		& \multicolumn{2}{c}{$\|e\|_{H^1(L^2)}$}
		& \multicolumn{2}{c}{$\|e\|_{L^\infty(L^2)}$}\\
		\cmidrule(lr){3-4}\cmidrule(lr){5-6}
		& & error & order & error & order\\
		\midrule
		\multirow{3}{*}{1}
		& $1/16$ & $6.18\text{e-}03$ & 1.99 & $3.14\text{e-}03$ & 1.99 \\
		& $1/32$ & $1.55\text{e-}03$ & 2.00 & $7.86\text{e-}04$ & 2.00 \\
		& $1/64$ & $3.87\text{e-}04$ & 2.00 & $1.97\text{e-}04$ & 2.00 \\
		\midrule
		\multirow{3}{*}{2}
		& $1/8$  & $6.18\text{e-}04$ & 2.99 & $2.59\text{e-}04$ & 3.00 \\
		& $1/16$ & $7.74\text{e-}05$ & 3.00 & $3.24\text{e-}05$ & 3.00 \\
		& $1/32$ & $9.67\text{e-}06$ & 3.00 & $4.06\text{e-}06$ & 3.00 \\
		\midrule
		\multirow{3}{*}{3}
		& $1/4$  & $2.35\text{e-}04$ & 3.95 & $9.28\text{e-}05$ & 3.98 \\
		& $1/8$  & $1.48\text{e-}05$ & 3.99 & $5.87\text{e-}06$ & 3.98 \\
		& $1/16$ & $9.27\text{e-}07$ & 4.00 & $3.68\text{e-}07$ & 4.00 \\
		\bottomrule
	\end{tabular}
\end{table}

\begin{figure}[!htp]        
	\centering
	\begin{minipage}{0.45\linewidth}
		\centering
		\includegraphics[width=\linewidth, height=0.25\textheight, keepaspectratio]{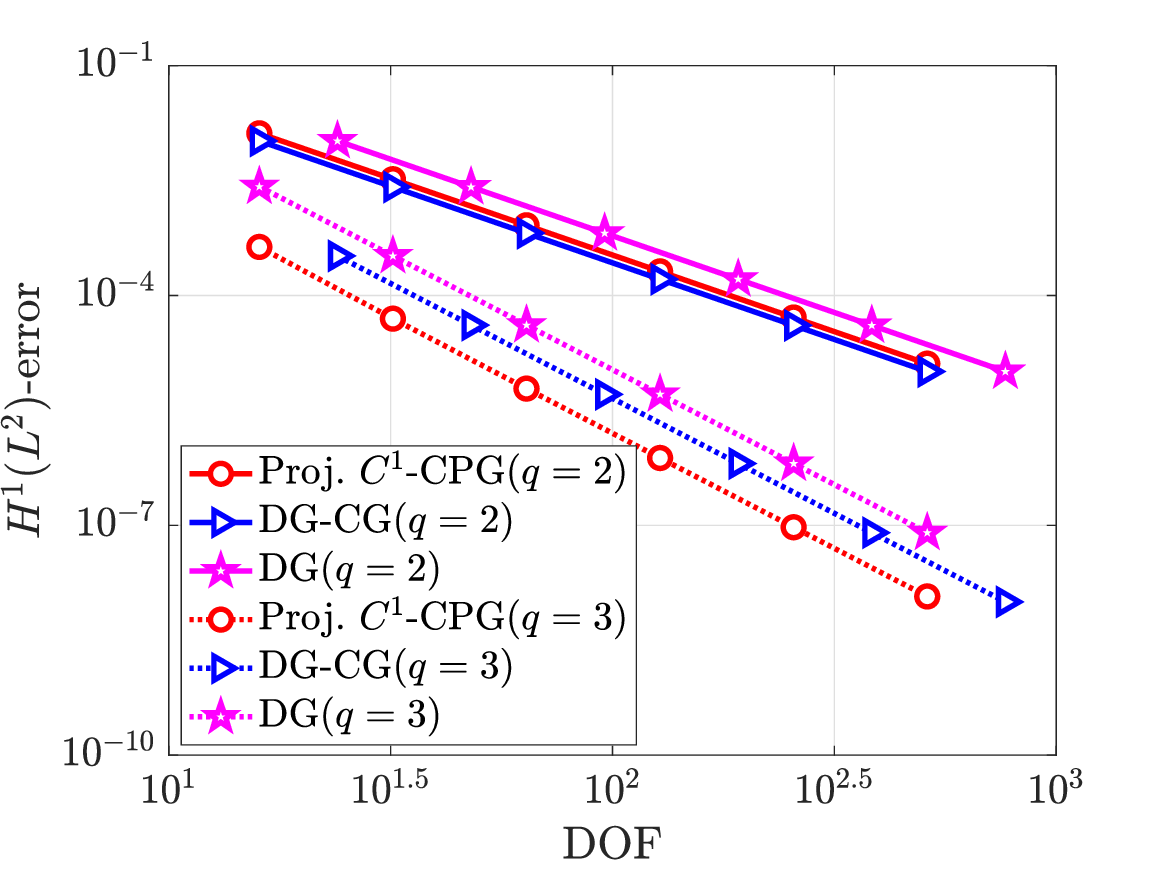}
		\captionsetup{width=\linewidth}  % 标题宽度比图片宽20%
	\end{minipage}      
	\begin{minipage}{0.45\linewidth}
		\centering
		\includegraphics[width=\linewidth, height=0.25\textheight, keepaspectratio]{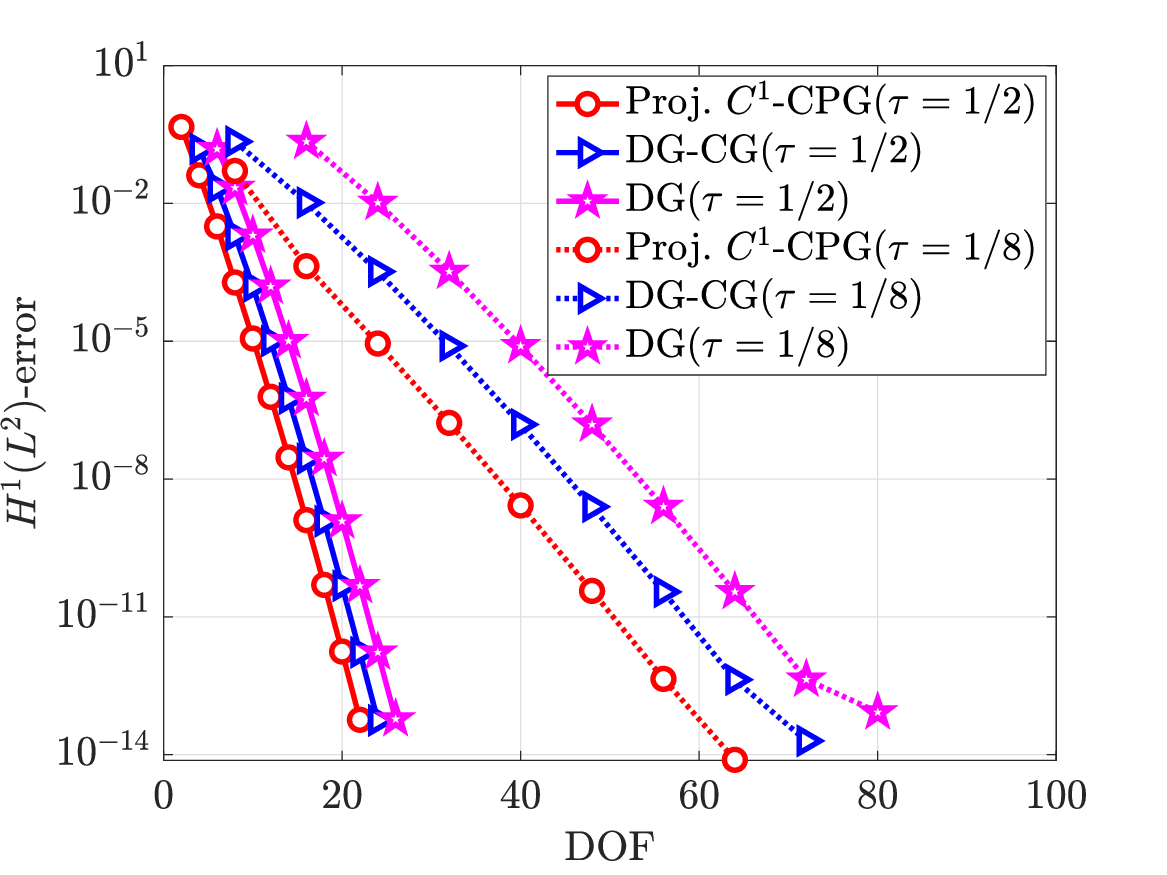}
		\captionsetup{width=\linewidth}
	\end{minipage}
	\caption{Example 1: $\|e\|_{H^1(L^2)}$ versus total temporal DOFs for projection-based $C^1$-CPG, DG-CG, and DG under temporal $h$-refinement (left) and $p$-refinement (right).}
	\label{fig:ex1-wp}
\end{figure}

Figure~\ref{fig:ex1-wp} compares
$\|e\|_{H^1(L^2)}$ for projection-based $C^1$-CPG, DG-CG, and DG
against the total number of temporal
degrees of freedom  
(see Table~\ref{tab:methods-struct}),
with fixed $(h,p)=(1/4,10)$.
Under temporal $h$-refinement with $q=2$,
the DG-CG scheme yields slightly smaller errors.
In the other cases, the projected scheme
generally achieves a given accuracy with fewer
temporal degrees of freedom.

\subsection{Example 2: long-time energy conservation and stability}\label{sec:ex2}
Consider the homogeneous wave equation on $\Omega=(0,1)^2$ with $\alpha=1$ and initial data     
\[
u_0(x,y)=\sin(\pi x)\sin(\pi y)+\tfrac12\sin(2\pi x)\sin(3\pi y),\qquad
u_1(x,y)=\sin(\pi x)\sin(2\pi y).   
\]
We use a uniform spatial mesh with $h=1/8$ and polynomial degree $p=4$.
The time step is fixed at $\tau=1/4$, and we test the temporal degrees
$q=2$ and $q=3$.

\begin{figure}[!htp]
	\centering
	\begin{minipage}{0.45\linewidth}
		\centering
		\includegraphics[width=\linewidth, height=0.25\textheight, keepaspectratio]{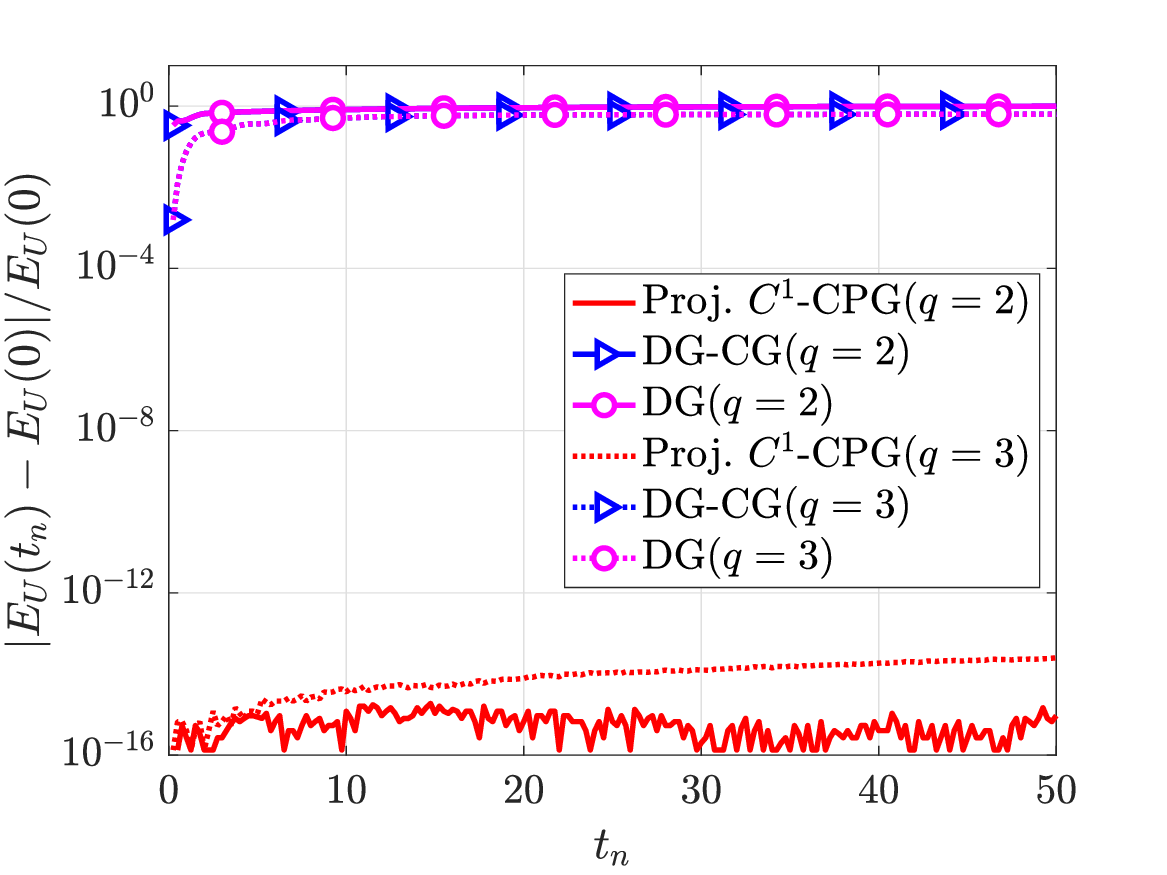}
		\captionsetup{width=\linewidth}
	\end{minipage}
	\begin{minipage}{0.45\linewidth}
		\centering
		\includegraphics[width=\linewidth, height=0.25\textheight, keepaspectratio]{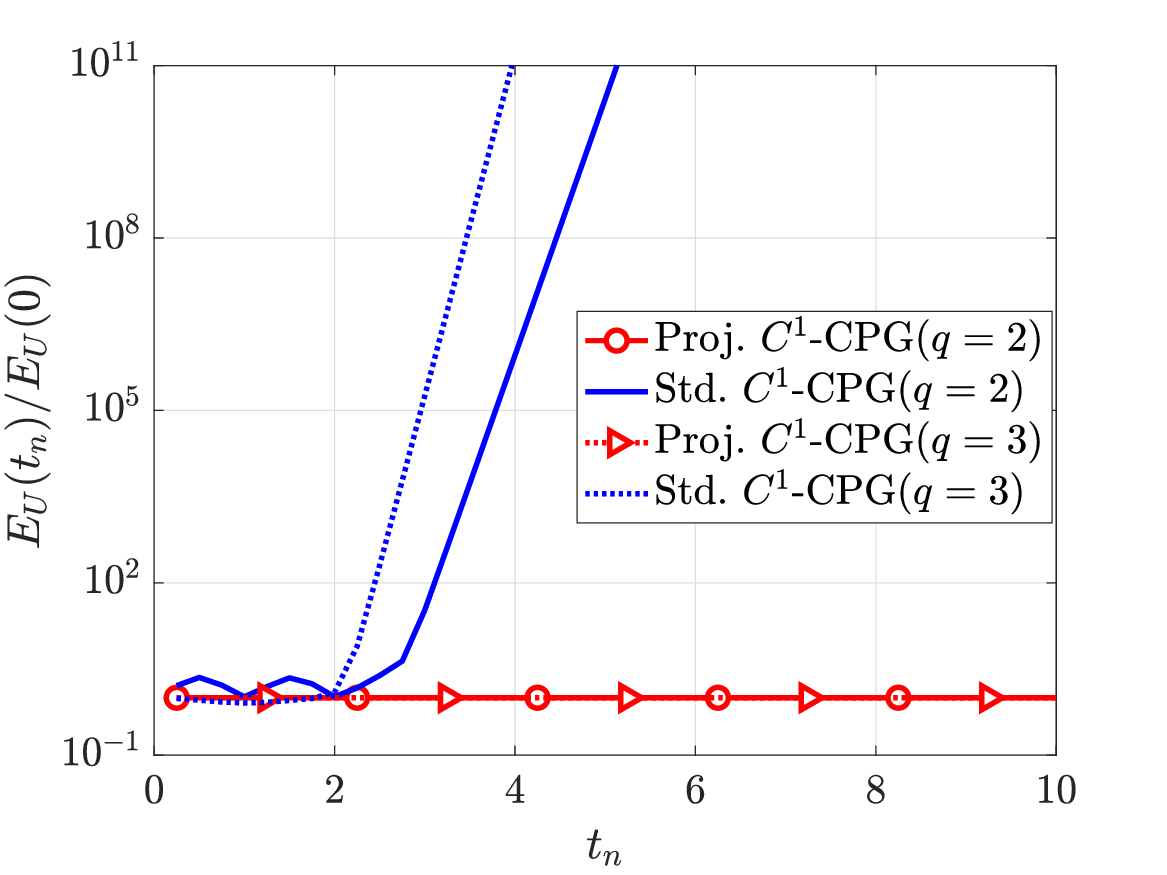}
		\captionsetup{width=\linewidth}
	\end{minipage}
	\caption{Example 2: relative nodal energy deviation up to $T=50$ (left) and normalized nodal energy up to $T=10$ (right).}
	\label{fig:ex2-energy}
\end{figure}

The left panel of Figure~\ref{fig:ex2-energy} shows the relative nodal
energy deviation over $[0,50]$. For both degrees, the projection-based
$C^1$-CPG scheme preserves the nodal energy to within roundoff, in
agreement with Theorem~\ref{thm:stability}. For DG-CG and DG, jumps in
the discrete velocity cause the nodal energy to decrease monotonically.
The corresponding curves overlap for each $q$, as expected from the
algebraic equivalence of DG-CG and DG established in Section~\ref{sec:comparison-methods}.

The right panel compares the normalized nodal energy of the projection-based and standard $C^1$-CPG schemes over $[0,10]$. 
For both degrees, the projection-based scheme maintains the energy ratio at one to within roundoff, 
whereas at the same time step the standard $C^1$-CPG scheme~\cite{WZTY-2024} exhibits rapid energy growth. 
This contrast confirms that introducing the temporal projection $\mathcal J_n$ in the stiffness term is essential 
for achieving unconditional stability and exact nodal energy conservation.

\section{Concluding remarks}\label{sec:conclusion}
We have developed and analyzed a  space-time Galerkin method for the linear second-order wave equation, combining conforming $hp$ finite elements in space with $C^1$-CPG time-stepping and an endpoint-preserving temporal projection in the stiffness term. Using an exact equivalence with a first-order $C^0$-CPG pair and a local time-weighted energy argument, we established parameter-independent unconditional stability and exact nodal energy conservation in the homogeneous case, and derived sharp, CFL-free space-time $hp$ error estimates on arbitrary time partitions. Numerical experiments confirmed the theoretical convergence rates and demonstrated accuracy, energy-conservation, and stability advantages over DG-CG, direct DG, and standard $C^1$-CPG schemes. Future work will focus on a posteriori error estimation for space-time $hp$-adaptivity and extensions to damped and nonlinear wave equations.

\end{document}